\documentclass[preprint,hidelinks,onefignum,onetabnum]{siamart251216}

\usepackage{amsfonts}
\usepackage{graphicx}
\usepackage{epstopdf}
\usepackage{algorithmic}

\usepackage{amsmath,amssymb,mathtools}
\usepackage{enumerate}
\usepackage{booktabs}
\usepackage{hyperref}
\usepackage{physics}

\ifpdf
  \DeclareGraphicsExtensions{.eps,.pdf,.png,.jpg}
\else
  \DeclareGraphicsExtensions{.eps}
\fi

\newsiamremark{remark}{Remark}
\newsiamremark{hypothesis}{Hypothesis}
\crefname{hypothesis}{Hypothesis}{Hypotheses}
\newsiamthm{claim}{Claim}
\newsiamremark{fact}{Fact}
\crefname{fact}{Fact}{Facts}
\newsiamremark{assumption}{Assumption}
\crefname{assumption}{Assumption}{Assumptions}
\AddToHook{env/assumption/begin}{\crefalias{theorem}{assumption}}

\headers{Convergence of Covariance-Preconditioned Langevin}{H. Y. Tan and Y. Chen}

\title{Affine Invariant Exponential Convergence for Covariance Preconditioned Mean-Field Langevin\thanks{This work is supported by National Science Foundation grant DMS-2608264.}}

\author{Hong Ye Tan\footnotemark[2] \and Yifan Chen\thanks{Department of Mathematics, University of California, Los Angeles\\ \email{\{hyt35,yifanchen\}@math.ucla.edu}.}}

\usepackage{amsopn}

\newcommand{\R}{\mathbb R}
\newcommand{\E}{\mathbb E}
\newcommand{\Var}{\operatorname{Var}}
\newcommand{\Cov}{\operatorname{Cov}}

\newcommand{\Id}{I}
\newcommand{\law}{\operatorname{Law}}
\newcommand{\osc}{\operatorname{osc}}

\newcommand{\laffp}{\bar\lambda_{\rm P}}
\newcommand{\laffls}{\bar\lambda_{\rm LS}}
\newcommand{\laffsm}{\bar{L}}
\DeclareMathOperator*{\esssup}{ess\,sup}
\ifpdf
\hypersetup{
  pdftitle={Convergence of Covariance-Preconditioned Langevin},
  pdfauthor={H. Y. Tan and Y. Chen}
}
\fi

\begin{document}

\maketitle

% REQUIRED
\begin{abstract}
We study covariance-preconditioned mean-field Langevin dynamics, which arise as the mean-field limit of affine-invariant ensemble Langevin methods for Bayesian inverse problems. A central analytic challenge is that covariance degeneracy can prevent convergence to the target. Under mild conditions on the initial and target distributions, we prove that the covariance remains uniformly positive definite in time. Combined with a log-Sobolev or Poincar\'e inequality, this yields exponential convergence in relative entropy or \(\chi^2\) divergence, respectively. These bounds are affine invariant and depend only on an optimal choice of coordinates, but they give slow rates when the initial divergence is large. We then provide precise estimates that quantify how the guaranteed decay rate improves as the covariance approaches the scale of the target covariance; the asymptotic exponents in these bounds depend only on the corresponding covariance-normalized log-Sobolev or Poincar\'e constants. Finally, we use propagation of chaos to transfer these mean-field results to finite-ensemble dynamics, and for Gaussian targets with Gaussian initial laws we show that the propagation of chaos bound holds uniformly in time.
\end{abstract}

% REQUIRED

% REQUIRED

\section{Introduction} 
\label{sec:introduction}

\subsection{Setting}
 
Let \(V\in C^1(\R^d)\) be such that \(\pi(\mathrm{d}x)=Z^{-1}e^{-V(x)}\dd{x}\) is a probability measure with finite second moments. A basic continuous-time model for sampling from \(\pi\) is the overdamped Langevin diffusion
\[
 \dd{X_t}=-\nabla V(X_t)\dd{t}+\sqrt{2}\dd{W_t}.
\]
Here \(W_t\) is a standard \(d\)-dimensional Brownian motion. For ill-conditioned targets, this diffusion can converge slowly, with different directions evolving on different time scales. A suitable preconditioner can accelerate convergence by accounting for this anisotropy. We study Langevin dynamics preconditioned by the covariance of the current distribution:
\begin{equation}
\label{eq:intro-sde}
 \dd{X_t} = -C_t\nabla V(X_t)\dd{t} + \sqrt{2C_t}\dd{W_t},
 \qquad C_t=\Cov(\rho_t),\qquad \rho_t=\law(X_t).
\end{equation} 
The dependence of \(C_t\) on \(\rho_t\) makes \eqref{eq:intro-sde} a
McKean--Vlasov equation.  The
corresponding nonlinear Fokker--Planck equation \cite{GIHLS2020,CarrilloVaes2021} is
\begin{equation}
\label{eq:intro-pde}
 \partial_t\rho_t
 =\nabla\cdot\bigl(C_t(\nabla\rho_t+\rho_t\nabla V)\bigr).
\end{equation}
 
One appealing property of \eqref{eq:intro-sde} is its so-called \textit{affine invariance}: if the initial and target distributions are transformed by an invertible affine map \(T(x)=Bx+b\), then a change of variables in \eqref{eq:intro-pde} shows that \(T_\#\rho_t\) evolves by the same equation with target \(T_\#\pi\), so that affinely related targets and initial laws generate affinely related evolutions.  Strictly speaking, this is an equivariance property, but we follow the ensemble sampler literature in calling the dynamics affine invariant. Several works \cite{GIHLS2020,GNR2020,BurgerEtAl2025} advocate \eqref{eq:intro-sde} on the grounds that, thanks to affine invariance, it converges at a rate independent of the target anisotropy for Gaussian targets or linear inverse problems. 
 
The primary goal of this paper is to develop a broader, principled theory of covariance preconditioning and affine invariance that covers more general, non-Gaussian targets.
 
\subsection{Existing work}
Equation~\eqref{eq:intro-sde} was introduced in \cite{GIHLS2020} as the formal mean-field limit of interacting Langevin particles whose empirical covariance preconditions both drift and diffusion; see \cite{DingLi2021,Vaes2024} for analyses of the mean-field limit.  Preconditioning of this type was developed earlier in \cite{greengard2015ensemblized,LeimkuhlerMatthewsWeare2018}. At finite ensemble size, however, preserving the product target as an invariant distribution requires an additional divergence correction term, which formally vanishes in the mean-field limit. This correction was discussed in \cite{NueskenReich2019} and incorporated into the affine-invariant interacting Langevin dynamics of \cite{GNR2020}. These dynamics have rich connections to gradient flows and, through derivative-free approximations, to ensemble Kalman filters \cite{GIHLS2020, GNR2020, ChenHuangHuangReichStuart2026}. Related affine-invariant, gradient-free, and localized particle methods were placed in a common Fokker--Planck framework in \cite{ReichWeissmann2021}. For a broader mean-field account of ensemble Kalman methods, we refer to \cite{CalvelloReichStuart2025}. 
 
More broadly, affine invariance as a design principle for ensemble Markov chain Monte Carlo (MCMC) goes back to Goodman and Weare \cite{GoodmanWeare2010}.  Related affine-invariant ensemble samplers have since been developed for Langevin-based diffusions \cite{greengard2015ensemblized,LeimkuhlerMatthewsWeare2018,GIHLS2020,GNR2020,LiuStuartWang2025} and for Hamiltonian Monte Carlo \cite{Chen2025AffineEnsemble}.  Affine-invariant sampling dynamics have also been formulated as gradient flows in the space of probability measures \cite{ChenHuangHuangReichStuart2026}. 
 
A central difficulty in analyzing \eqref{eq:intro-sde} is that the covariance, which enters both the drift and the diffusion, evolves in time. A particular problem arises when it degenerates: if \(C_t\) vanishes in some direction, then neither the drift nor the diffusion moves the dynamics in that direction. When \(V\) is quadratic, the mean and covariance satisfy closed-form equations, from which one can show that such degeneration does not occur. This structure has enabled direct convergence, stability, and mean-field analyses \cite{GIHLS2020,DingLi2021,CarrilloVaes2021}, as well as entropy and Wasserstein estimates based on covariance-modulated transport geometry \cite{BurgerEtAl2025}.
 
Beyond the quadratic case, the convergence argument in \cite{GIHLS2020} assumes a uniform-in-time lower bound on \(C_t\). Such a bound, together with exponential convergence in relative entropy, has been proved when \(V\) is a positive-definite quadratic plus a globally Lipschitz perturbation \cite{RinghSharma2025}. For potentials with polynomial growth and convexity at infinity, the fixed-point argument in \cite[Prop.~2]{Vaes2024} gives global well-posedness and bounds the inverse covariance on each finite time interval. Our aim is to treat a broader class of targets and to obtain uniform-in-time results.
 
A similar difficulty arises for finite-ensemble dynamics, where the empirical covariance can become singular. For the affine-invariant Langevin dynamics, \cite{GNR2020} proves nondegeneracy and ergodicity in continuous time, and \cite{tan2026geometric} proves geometric ergodicity in continuous time and for certain discretizations. For a kinetic variant, \cite{tan2026pickles} proves ergodicity under weak growth assumptions. All of these works rely on carefully constructed Lyapunov functions to control collapse of the covariance.

\subsection{Summary of this work} 
We summarize our key contributions in this section and present the main technical results in Section \ref{sec-main-results}. In this paper, we prove a uniform-in-time covariance lower bound for \eqref{eq:intro-sde} in a general setting, assuming that \(\nabla V\) is Lipschitz, the initial and target laws have finite second moments, and the initial law has finite relative entropy with respect to the target. Combined with a log-Sobolev inequality, such a bound yields exponential convergence by a standard dissipation argument. However, using this lower bound directly can lead to slow rates, since it ignores the fact that the covariance improves and converges to that of the target. For example, the guaranteed entropy decay rate in \cite{RinghSharma2025} depends on the smallest eigenvalue of the initial covariance. We seek affine-invariant convergence estimates that account for this improvement.

To this end, we develop affine-invariant exponential convergence estimates under covariance-normalized log-Sobolev or Poincar\'e inequalities. These include rates that improve in time, explicit non-asymptotic bounds on the warmup times, and asymptotic estimates. For finite ensembles of interacting particles, we give a propagation of chaos argument for the corrected ensemble dynamics studied in \cite{GNR2020}, which transfers the affine-invariant estimates to the finite-particle setting. For Gaussian targets and Gaussian initial laws, this propagation of chaos bound holds uniformly in time.

\subsection{Main results}
\label{sec-main-results}
We present our main results in more details in this section. Let \(\rho_t=\law(X_t)\) for the dynamics \eqref{eq:intro-sde} started from \(\rho_0\). We write \(C_t=\Cov(\rho_t)\), and let \(m_\pi\) and \(\Sigma_\pi\) be the mean and covariance of \(\pi\) respectively.

\subsubsection{Covariance lower bounds} Our first result is a uniform-in-time lower bound on the covariance as well as well-posedness of the dynamics.
\begin{theorem}\label{thm:wellposed}
    Assume that $V \in C^1$, $\nabla V$ is $L$-Lipschitz, and $\pi \in \mathcal{P}_2$. For any initial distribution $\rho_0 \in \mathcal{P}_2$ satisfying $\rho_0 \ll \pi$ and with relative entropy $H(\rho_0 \mid \pi) < \infty$, \cref{eq:intro-sde} has a unique global strong solution. Furthermore, the relative entropy is non-increasing, and there exists a constant $M_\pi \le \sqrt{L/(2\pi)}$ such that for all $t \ge 0$,
    \begin{equation}\label{eq:covLowerBound}
        C_t \succeq c_0 I,\quad c_0 \coloneqq \frac{e^{-2 H(\rho_0 \mid\pi)}}{2 \pi e M_\pi^2}.
    \end{equation}
\end{theorem}
The covariance bound is proved by relating the covariance to the relative entropy in \Cref{sec:wellposed}, while global well-posedness follows the arguments of \cite{Vaes2024} and is deferred to Appendix~\ref{app:wellposed}. Here, the constant \(M_\pi\) is the supremum of the \(L^\infty\) norms of the one-dimensional marginal densities of \(\pi\); see \Cref{sec:notation} for the precise definition. When \(\nabla V\) is \(L\)-Lipschitz, \Cref{lem:smooth-marginals} gives the simple bound \(M_\pi\le\sqrt{L/(2\pi)}\). We note that $M_\pi$ can still be finite even without a Lipschitz gradient, and the above result can be extended for distributions with more general tails; see Remark \ref{remark-general-tail}.

Under a log-Sobolev inequality, this result yields exponential convergence of the dynamics; see \Cref{sec:wellposed} or \cite{GIHLS2020}. However, this rate is not affine invariant, and it depends on the lower bound \(c_0\), which decays exponentially in the initial relative entropy \(H_0\coloneqq H(\rho_0\mid\pi)\). On the other hand, if \(\rho_t\) converges to \(\pi\) in \(W_2\), then \(C_t\) converges to \(\Sigma_\pi\). One should therefore expect an asymptotic decay rate similar to that of Langevin dynamics with fixed preconditioning \(\Sigma_\pi\), which is affine invariant.

\subsubsection{Affine invariant exponential convergence}
Our next results establish such improved rates. Since the dynamics are affine invariant, we can work directly with affine-invariant quantities. Define the normalizing map \(S_\pi\), the normalized target \(\bar\pi\), and the normalized potential \(\bar V\) by
\begin{equation}\label{eqs:normalizing}
 S_\pi(x)=\Sigma_\pi^{-1/2}(x-m_\pi),
 \qquad
 \bar\pi=(S_\pi)_\sharp\pi,
 \qquad
 \bar V(z)=V(m_\pi+\Sigma_\pi^{1/2}z).
\end{equation}
Then \(\bar\pi\propto e^{-\bar V}\) has zero mean and identity covariance, and it is an affine-invariant object. We state our results in terms of affine-invariant functional inequalities and regularity constants. In particular, the rates and warmup times are also affine invariant.

\begin{theorem}\label{thm:sec1lsi}
    Assume that $V \in C^1$ has Lipschitz gradient, and $\pi \in \mathcal{P}_2$. Let $\bar \pi \propto \exp(-\bar V)$ be the normalized distribution with identity covariance, and suppose that $\bar \pi$ has positive log-Sobolev constant $\bar \lambda_{\rm LS}>0$. 
    
    Further define $\kappa_{\rm LS,aff}$ to be the best possible condition number of $\pi$ over any invertible linear transformation, which itself is affine invariant:
    \[\kappa_{\rm LS,aff} \coloneqq \inf_{A \in {\rm GL}(d)}\frac{\operatorname{Lip}(\nabla \log A_\sharp \pi)}{\lambda_{\rm LS}(A_\sharp \pi)},\]
    where $\mathrm{GL}(d)$ denotes the general linear group of $\R^d$. If $\rho_0 \ll \pi$ with $H(\rho_0 \mid \pi) < \infty$, then the following holds.
    \begin{enumerate}[(i).]
        \item The relative entropy $H_t = H(\rho_t \mid \pi)$ satisfies 
        \[\
         H_t\le H_0\exp
         (-2 \kappa_{\rm LS,aff}^{-1}e^{-2H_0-1}
         t),
         \qquad t\ge0;
        \]
        \item The asymptotic rate satisfies
        \begin{equation*}
         \limsup_{t\to\infty}\frac1t\log H_t
         \le-2\bar \lambda_{\rm LS};
        \end{equation*}
        \item For any $\varepsilon \in (0,1)$, there exists a time $T_\varepsilon \ge0$ satisfying
\begin{equation*}
 T_\varepsilon
 \le \left(H_0 + \kappa_{\rm LS,aff} \log \frac{8H_0}{\bar \lambda_{\rm LS}} - \frac{\bar \lambda_{\rm LS}}{8}\right)_+ + \frac{1}{\bar \lambda_{\rm LS}}\left(1 + \log 2 + \log\frac{1}{\varepsilon}\right)
\end{equation*}
such that for every \(t\ge T_\varepsilon\), the improved covariance lower bound and rates hold:
\[
 C_t\succeq(1-\varepsilon)\Sigma_\pi,
 \qquad
 H_t\le 
 e^{-2(1-\varepsilon)\bar\lambda_{\rm LS}(t-T_\varepsilon)} H_{T_\varepsilon}.
\]
    \end{enumerate}
\end{theorem}

Parts (i) and (ii) follow directly from the covariance lower bound in \Cref{thm:wellposed} and Talagrand's inequality, applied in appropriate coordinates. Part (iii) quantifies how quickly the dynamics approach the asymptotic rate in (ii). It is proved by lower bounding the covariance in terms of the Wasserstein distance, and combining with differential inequalities for the relative entropy. In the bound on $T_\varepsilon$, the first term bounds the warmup time needed for the relative entropy to fall below $\bar \lambda_{\rm LS}/8$. After this warmup, the covariance reaches $(1-\varepsilon)\Sigma_\pi$ within an additional time of order $\bar \lambda_{\rm LS}^{-1} \log \varepsilon^{-1}$, which depends only on the affine-invariant constant $\bar \lambda_{\rm LS}$.
 
To address the sharpness of these two terms, we construct critical examples in a companion note \cite{lai2026covariance}, which show that both the linear dependence on the affine-invariant condition number $\kappa_{\rm LS,aff}$ and the $\bar \lambda_{\rm LS}^{-1} \log \varepsilon^{-1}$ term are necessary. The dependence on $H_0$ is discussed in Appendix~\ref{sec:sharpness}.

The next theorem gives the corresponding warmup estimate under a Poincar\'e inequality for $\bar{\pi}$. Here we write $\log (x)_+ \coloneqq \log \max(x,1)$.
\begin{theorem}\label{thm:sec1poincare}
    Assume that $V \in C^1$ has Lipschitz gradient, and $\pi \in \mathcal{P}_2$. Let $\bar \pi \propto \exp(-\bar V)$ be the normalized distribution, and assume that $\bar \pi$ has positive Poincar\'e constant $\laffp>0$. Define $\kappa_{\rm P,aff}$ as the best possible affine invariant condition number of $\pi$,
    \[\kappa_{\rm P,aff} \coloneqq \inf_{A \in {\rm GL}(d)}\frac{\operatorname{Lip}(\nabla \log A_\sharp \pi)}{\lambda_{\rm P}(A_\sharp \pi)}.\]
    
    If $\rho_0 \ll \pi$ with $R_0 = \chi^2(\rho_0 \mid \pi) < \infty$, then the following holds.
    For any $\varepsilon \in (0,1)$, there exists a time $T_\varepsilon \ge0$ satisfying
\begin{equation*}
 T_\varepsilon
 \le H_0 + \kappa_{\rm P, aff} \log \left(\frac{16 R_0}{\bar \lambda_{\rm P}}\right)_+ + \frac1{\bar{\lambda}_{\rm P}}\log\frac{1}{\varepsilon}
\end{equation*}
such that for every \(t\ge T_\varepsilon\), the improved covariance lower bound and rates hold:
\[
 C_t\succeq(1-\varepsilon)\Sigma_\pi,
 \qquad
 \chi^2(\rho_t \mid \pi)\le 
 e^{-2(1-\varepsilon)\bar \lambda_{\rm P}(t-T_\varepsilon)} \chi^2(\rho_{T_\varepsilon} \mid \pi).
\]
\end{theorem}
We note that these above functional inequalities for $\bar{\pi}$ correspond to covariance-normalized versions of functional inequalities for $\pi$, defined in Section \ref{sec-affine-invariant-fi}. These functional inequalities hold for a wide class of targets, and are standard in the convergence literature. We present some examples in Section \ref{sec-application-log-concave-perturbation}. In particular, there is a universal lower bound for the covariance-normalized Poincar\'e constant over the class of log-concave probability measures \cite{bizeul2026presenting,song20261}. Proofs of the above two theorems are presented in \Cref{sec:rates}.

\subsubsection{Finite ensemble convergence}
While the previous results consider the mean field dynamics, the rates can also be transferred to finite ensembles. We consider the \textit{corrected} affine invariant ensemble Langevin dynamics, defining a diffusion over $\R^{d \times J}$, where $J$ is the ensemble size,
\begin{equation}
\label{eq:intro-ensemble}
 \dd{X_t^{i,J}}
 =-C_t^J\nabla V(X_t^{i,J})\dd{t}
 +\frac{d+1}{J}(X_t^{i,J}-m_t^J)\dd{t}
 +\sqrt{2C_t^J}\dd{W_t^i},
 \quad i=1,...,J.
\end{equation}
Here the \(W^i\) are independent $d$-dimensional Brownian motions, with $m_t^J$ and $C_t^J$ being the empirical mean and empirical covariance of $\{X_t^{i,J}\}_{i=1}^J$ respectively. The middle correction term is added so that $\pi^{\otimes J}$ is a stationary distribution \cite{NueskenReich2019,GNR2020}. For fixed \(d\), the correction has a coefficient of order \(J^{-1}\) and does not contribute to the formal mean-field limit \eqref{eq:intro-sde}.

In \Cref{sec:chaos}, we show that an argument similar to that of Vaes \cite{Vaes2024} gives propagation of chaos from \cref{eq:intro-ensemble} to \cref{eq:intro-sde} on finite time intervals. For Gaussian targets and Gaussian initial laws, we prove the following stronger, \textit{uniform-in-time} estimate.

\begin{theorem}
\label{thm:gaussian-uniform-chaos}
Let the target and initialization be nondegenerate Gaussian. Suppose that the corrected finite-ensemble dynamics \eqref{eq:intro-ensemble} are initialized with i.i.d.\ samples of $\rho_0$. There exists an integer \(J_*=J_*(d)\), and a constant
\(K<\infty\) depending only on \(d\) and the normalized initial mean and covariance, such that for every
\(J> J_*\) and \(1\le k\le J\),
\begin{equation}\label{eq:uniformPropChaosGaussian}
 \sup_{t\ge0}W_{2,\Sigma_\pi^{-1}}^{(k)}\!\left(
 \rho_t^{J,(k)},\rho_t^{\otimes k}\right)
 \le\sqrt{\frac KJ},
\end{equation}
where $\rho_t^{J,(k)}$ denotes the marginal distribution of the first $k$ particles under \eqref{eq:intro-ensemble}, $\rho_t$ is the law under the mean field dynamics \cref{eq:intro-sde}, and $W_{2, \Sigma_\pi^{-1}}^{(k)}$ is the averaged Wasserstein-2 distance with cost $\|x-y\|_{\Sigma_\pi^{-1}}^2$, defined as 
\[
 W_{2,\Sigma_\pi^{-1}}^{(k)}(\mu,\nu)^2
 \coloneqq \inf_{\gamma\in\Gamma(\mu,\nu)}
 \frac1k\int\sum_{\ell=1}^k
 |x_\ell-y_\ell|_{\Sigma_\pi^{-1}}^2\dd{\gamma(x,y)} = \frac{1}{k} W_{2,I_k \otimes \Sigma_\pi^{-1}}^2(\mu,\nu).
\]
Moreover, there exists a constant $A_0$ depending on $\rho_0$ and $\pi$ such that the finite ensemble converges to the target distribution as
\begin{equation}\label{eq:triangleGaussian}
    W_{2,\Sigma_\pi^{-1}}^{(k)}\!\left(
 \rho_t^{J,(k)},\pi^{\otimes k}\right)
 \le\sqrt{\frac KJ}+A_0e^{-t},
 \qquad t\ge0.
\end{equation}
\end{theorem}

The finite ensemble bound \cref{eq:triangleGaussian} follows from comparing the finite ensemble dynamics to the mean field dynamics, and using the Gaussian closed form evolution for the latter. More generally, using the triangle inequality with mean field convergence results such as \Cref{thm:sec1lsi,thm:sec1poincare}, propagation of chaos results can give nonasymptotic convergence of the finite ensemble dynamics \cref{eq:intro-ensemble}. These are made explicit in \Cref{sec:chaos}.

\subsection{Organization}
This work is structured as follows. \Cref{sec:notation} provides some basic notation and introduces affine invariant functional inequalities. \Cref{sec:wellposed} proves the uniform-in-time covariance lower bound of \Cref{thm:wellposed}. \Cref{sec:rates} proves the affine invariant rates presented in \Cref{thm:sec1lsi,thm:sec1poincare}. \Cref{sec:chaos} discusses finite-time propagation of chaos for some corrected finite ensemble dynamics, and the stronger uniform-in-time result for Gaussians in \Cref{thm:gaussian-uniform-chaos}, and we conclude in \Cref{sec-discussion}. Longer proofs and numerical verifications are deferred to the appendix and supplementary material. 

\section{Notations}\label{sec:notation}
We will assume throughout that $V$ is $C^1$ with Lipschitz $\nabla V$, and that $\pi \propto \exp(-V)$ has finite second moments with mean and covariance $m_\pi, \Sigma_\pi$ respectively. Given a unit vector $\theta \in \mathbb{S}^{d-1}$, define the corresponding linear form $\theta^* \coloneqq \langle \cdot, \theta\rangle$. We define $p_{\pi, \theta}$ as the density of $\theta^*_\sharp \pi$, and $M_\pi \coloneqq \sup_{|\theta|=1} \|p_{\pi, \theta}\|_{L^\infty}$.

Given a symmetric positive definite matrix $A \succ 0$, we let $\|x\|_A^2 = x^\top Ax$, and write $W_{2,A}$ for the weighted Wasserstein-2 distance with respect to this norm.

Given a distribution $\rho \in \mathcal{P}_2(\R^d)$, we let $m(\rho)$ and $C(\rho)$ denote its mean and covariance respectively. If $\rho \ll \pi$, the relative entropy and the $\chi^2$ divergence are defined in terms of the Radon--Nikodym derivative $u$ as
\begin{equation*}
    H(\rho \mid \pi) = \int u \log u \dd{\pi},\quad \chi^2 (\rho \mid \pi) = \int (u-1)^2\dd{\pi},\quad u = \frac{\dd{\rho}}{\dd\pi}.
\end{equation*}
When $\rho_t$ is the solution of \cref{eq:intro-sde}, we let $H_t \coloneqq H(\rho_t \mid \pi)$ and $R_t \coloneqq \chi^2(\rho_t \mid \pi)$. We will also need the notion of a scaled relative Fisher information. Given $A \succ 0$, we define the \(A\)-weighted relative Fisher information by
\[
        \mathcal{I}_A(\rho\mid\pi)
        =4\int(\nabla\sqrt u)^\top A\nabla\sqrt u\dd{\pi}=\int(\nabla\log u)^\top A\nabla\log u\dd{\rho}.
\]
where the second equality holds if \(u\) is smooth and positive. We abbreviate the unweighted relative Fisher information \(\mathcal{I}_{\Id}\) to \(\mathcal{I}\).

\subsection{Affine invariant functional inequalities}
\label{sec-affine-invariant-fi}
We define some affine invariant quantities by normalizing $\pi$ to have zero mean and identity covariance, or by considering an infimum over all linear transformations. Recall the normalizing map is $S_\pi(x) = \Sigma_\pi^{-1/2} (x - m_\pi)$, and let $\bar \pi = (S_\pi)_\sharp \pi \propto \exp(-\bar V)$ as in \cref{eqs:normalizing}. 
\begin{definition}
    For $\pi \propto \exp(-V) \in \mathcal{P}_2$, we define the \emph{affine invariant log-Sobolev and Poincar\'e constants} $\laffls, \laffp$ as the corresponding log-Sobolev and Poincar\'e constants of $\bar \pi$ respectively. Equivalently, they are
    \begin{align}
    \label{eq:affine-lsi-def}
            \laffls(\pi)
            &=\inf_{\substack{u\ge0,\ \int u\dd{\pi}=1\\
                              0<H(u\pi\mid\pi)<\infty}}
            \frac{\mathcal{I}_{\Sigma_\pi}(u\pi\mid\pi)}{2H(u\pi\mid\pi)},\\
    \label{eq:affine-poincare-def}
            \laffp(\pi)
            &=\inf_{\substack{g\in H^1(\pi)\\ \Var_\pi(g)>0}}
            \frac{\int \nabla g^\top\Sigma_\pi\nabla g\dd{\pi}}{\Var_\pi(g)}.
    \end{align}
\end{definition}
Here $H^1(\pi)$ is the $\pi$-weighted Sobolev space of $L^2(\pi)$ functions with $L^2(\pi)$ weak derivative. These are covariance-normalized functional inequalities for $\pi$.

We also use the Lipschitz constant and the marginal density bound of the normalized target. Both are finite by the Lipschitz assumption and \Cref{lem:smooth-marginals}:
\begin{align}
 \laffsm(\pi)
 &\coloneqq\operatorname{Lip}(\nabla\bar V),\quad 
 M_\pi^{\rm aff}
 \coloneqq\sup_{\theta\in\mathbb S^{d-1}}
 \|p_{\bar\pi,\theta}\|_{L^\infty}.
\end{align}

We further define the \textit{affine invariant condition numbers} as follows. Under either the log-Sobolev inequality or Poincar\'e inequality, we consider the family of invertible linear transformations $A \in {\rm{GL}}(d)$. Letting $\pi_A \coloneqq A_\sharp \pi \propto \exp(-V_A)$, where $V_A(x) \coloneqq V(A^{-1}x)$, we define
\begin{equation}\label{eq:kappaAffine}
    \kappa_{\rm LS,aff}(\pi) \coloneqq \inf_{A \in {\rm{GL}}(d)} \frac{\operatorname{Lip}(\nabla V_A)}{\lambda_{\rm LS}(\pi_A)},\quad \kappa_{\rm P,aff}(\pi) \coloneqq \inf_{A \in {\rm{GL}}(d)} \frac{\operatorname{Lip}(\nabla V_A)}{\lambda_{\rm P}(\pi_A)}.
\end{equation}
We note that these are finite under their respective assumptions on $\pi$. Furthermore, the condition numbers are at least 1, and there exists an invertible $A$ attaining the infima, not necessarily unique. Short proofs of these facts are provided in \Cref{applem:affcondnum}. We drop the subscripts and simply write $\kappa_{\rm aff}$ for either affine invariant condition number. 

We will refer to the change of variables $A$ that attains the infimum in \cref{eq:kappaAffine} as \textit{minimal-conditioning}, and denote the corresponding pushforward as $\tilde \pi = A_\sharp \pi$. The log-smoothness constant and functional inequality constants of $\tilde \pi$ will be denoted as $\tilde L = \operatorname{Lip}(\nabla V_A)$, $\tilde \lambda = \lambda(\tilde \pi)$ respectively, so that $\kappa_{\rm aff} = \tilde L \tilde \lambda^{-1}$. Moreover, all the above constants are affine invariant.

\color{black}
\section{Covariance lower bound and global solutions}\label{sec:wellposed}
This section presents the result underlying our Theorem \ref{thm:wellposed}. We begin with a covariance bound in terms of relative entropy. The argument is related to the fact that Gaussians maximize entropy for fixed covariance \cite[Thm. 8.6.5]{cover1991elements}. We recall that $M_\pi$ is defined as the supremum of the \(L^\infty\) norms of the one-dimensional marginal densities in Section \ref{sec:notation}.
\begin{lemma}\label{lem:entropy-cov-floor}
Let \(\nu,\pi \in\mathcal P_2(\R^d)\) satisfy \(\nu\ll\pi\) and
\(H(\nu\mid\pi)<\infty\).  If \(M_\pi<\infty\), then
\begin{equation}
\label{eq:entropy-cov-floor}
        C(\nu)\succeq
        \frac{e^{-2H(\nu\mid\pi)}}{2\pi e\,M_\pi^2}\,\Id.
\end{equation}
\end{lemma}

\begin{proof}
Fix a unit vector \(\theta\), and let \(\nu_\theta = \theta^*_\sharp \nu\) and \(\pi_\theta = \theta^*_\sharp \pi\)
denote the corresponding one-dimensional marginals.  Then
\(\nu_\theta\ll\pi_\theta\), and the data processing inequality gives
\(H(\nu_\theta\mid\pi_\theta)\le H(\nu\mid\pi)\).
Let \(m_\theta\) and \(\sigma_\theta^2\) be the mean and variance of
\(\nu_\theta\).  If \(\sigma_\theta^2=0\), then \(\nu_\theta\) is singular, which is impossible by Lebesgue decomposition because \(\nu_\theta\ll\pi_\theta\) and
\(\pi_\theta\) is non-atomic.  Thus \(\sigma_\theta^2>0\).

For \(P\ll Q\) and bounded measurable \(\varphi\), the Donsker--Varadhan variational inequality \cite[Cor.\ 4.14]{boucheron2003concentration} gives
\begin{equation}
\label{eq:entropy-variational}
 H(P\mid Q)\ge \int\varphi\dd{P}-\log\int e^\varphi\dd{Q}.
\end{equation}
For \(a>0\), apply this with \(P=\nu_\theta\), \(Q=\pi_\theta\), and
\(\varphi_N(y)=\max\{-a(y-m_\theta)^2,-N\}\), and then let \(N\to\infty\).
The limit with $\varphi = -a(y-m_\theta)^2$ follows by dominated convergence, since
\(|\varphi_N(y)|\le a(y-m_\theta)^2\), $\nu$ has finite second moment, and \(e^{\varphi_N}\le1\).
By the definition of \(M_\pi\),
\begin{align*}
 H(\nu\mid\pi)
 &\ge H(\nu_\theta\mid\pi_\theta)\\
 &\ge-a\sigma_\theta^2
 -\log\int e^{-a(y-m_\theta)^2}\dd{\pi_\theta(y)}\\
 &\ge-a\sigma_\theta^2
 -\log\left(M_\pi\sqrt{\frac{\pi}{a}}\right).
\end{align*}
Taking \(a=(2\sigma_\theta^2)^{-1}\) gives
\[
 H(\nu\mid\pi)
 \ge-\log M_\pi-\frac12\log(2\pi e\,\sigma_\theta^2),
\]
and hence
\[
 \theta^\top C(\nu)\theta=\sigma_\theta^2
 \ge\frac{e^{-2H(\nu\mid\pi)}}{2\pi e\,M_\pi^2}.
\]
Since \(\theta\) was arbitrary, the matrix inequality follows.
\end{proof}

If \(\nabla V\) is \(L\)-Lipschitz, the sliced density is bounded by \(M_\pi\le\sqrt{L/(2\pi)}\); see \Cref{lem:smooth-marginals}. The Lipschitz dependence can be removed if $\pi$ is log-concave and isotropic, in which case \(M_\pi\le 1\) \cite[Lem.~5.5(a)]{LovaszVempala2007}. Moreover, under the affine invariant normalization, we have the following corollary.
\color{black}
\begin{corollary}\label{cor:entropyboundaffinv}
Let \(\nu,\pi \in\mathcal P_2(\R^d)\) satisfy \(\Sigma_\pi\succ0\), \(\nu\ll\pi\) and
\(H(\nu\mid\pi)<\infty\).  If \(M_\pi^{\rm aff}<\infty\), then
\begin{equation}
        C(\nu)\succeq
        \frac{e^{-2H(\nu\mid\pi)}}{2\pi e(M_\pi^{\rm aff})^2} \Sigma_\pi.
\end{equation}
\end{corollary}
\begin{proof}
    Apply \Cref{lem:entropy-cov-floor} to the normalized distributions $(S_\pi)_\sharp \nu, (S_\pi)_\sharp \pi$.
\end{proof}

The covariance bound can be used to prove global well-posedness in \Cref{thm:wellposed}. Following \cite[App.~A.3]{Vaes2024}, we first construct local solutions using a fixed point argument. Since the covariance is locally positive definite, \Cref{lem:frozen-energy} gives local entropy dissipation. The lower bound \cref{eq:entropy-cov-floor} then gives a uniform lower bound on \(C_t\), while a second-moment estimate bounds it from above on each finite time interval. These two bounds allow for global continuation of the solution, satisfying entropy dissipation. The uniform-in-time bound \eqref{eq:covLowerBound} then follows from \Cref{lem:entropy-cov-floor} and \(H_t\le H_0\). The full proof is given in Appendix~\ref{app:wellposed}.

\begin{remark}
\label{remark-general-tail}
    Although \Cref{thm:wellposed} assumes a globally Lipschitz gradient, \cite[Prop.~2]{Vaes2024} proves global well-posedness for a class of potentials with polynomial growth and convexity at infinity, including superquadratic potentials, albeit under stronger initial moment assumptions. Under these assumptions, the Fokker--Planck equation \cref{eq:intro-pde} is well-posed and preserves \(\pi\), and \(H_t\le H_0\) by data processing. The growth conditions imply \(M_\pi<\infty\), and therefore \eqref{eq:covLowerBound} gives a uniformly lower bounded covariance whenever \(H_0<\infty\) in these more general settings.
\end{remark}

Combining the covariance lower bound $C_t \succeq c_0 I$ with the appropriate functional inequalities, we obtain exponential convergence in relative entropy and $\chi^2$ divergence. If $\pi$ has log-Sobolev constant $\lambda_{\rm LS}>0$, then 
\begin{equation*}
    -\dot H_t=\mathcal{I}_{C_t}(\rho_t\mid\pi)
 \ge c_0 \mathcal{I}(\rho_t\mid\pi)
 \ge 2\lambda_{\rm LS}c_0H_t
\end{equation*}
for almost every \(t>0\), where the first inequality holds from the lower bound $C_t \succeq c_0 I$. If instead \(R_0<\infty\) and \(\pi\) has Poincar\'e constant $\lambda_{\rm P}>0$, then letting $u_t = \mathrm{d}\rho_t/\mathrm{d}\pi$,
\[
 -\dot R_t
 =2\int\nabla u_t^\top C_t\nabla u_t\dd{\pi}
 \ge2\lambda_{\rm P}c_0R_t.
\]

In short, Gr\"onwall's inequality gives the exponential rates $H_t \le H_0 \exp(-2\lambda_{\rm LS}c_0 t)$ and $R_t \le R_0 \exp(-2\lambda_{\rm P} c_0 t)$ respectively. 

While these estimates hold from time zero, they can be slow as they depend on $c_0$, which depends on the initial divergence. Furthermore, they are not affine invariant, which can lead to worse than necessary lower bounds. However, the covariance will converge to the covariance of the target, yielding improved covariance lower bounds and therefore improved rates for later times. The next sections quantify this phenomenon, giving affine invariant warmup times at which the improved covariance lower bound appears, as well as rates independent of the initial distribution. 

\section{Affine invariant convergence under covariance-normalized functional inequalities}\label{sec:rates}
We now present results that attain affine invariant convergence rates, under the log-Sobolev or Poincar\'e functional inequalities. We then discuss examples of potentials that are convex, or strongly convex plus bounded perturbation. 

\subsection{Entropy decay under log-Sobolev}

\begin{proof}[Proof of \Cref{thm:sec1lsi}]
Let $A \in \mathrm{GL}(d)$ attain the infimum in \cref{eq:kappaAffine}, and let $\tilde \pi = A_\sharp \pi$, $\tilde L = \operatorname{Lip}(\nabla \log A_\sharp \pi)$, and $\tilde \lambda_{\rm LS} = \lambda_{\rm LS}(A_\sharp \pi)$. We have that $\kappa_{\rm aff} = \tilde L \tilde \lambda_{\rm LS}^{-1}$.

Under the log-Sobolev inequality, $\bar \pi$ satisfies the Talagrand inequality \cite{OttoVillani2000}: for any $\nu \ll \bar \pi$,  
\begin{equation}\label{eq:talagrand}
    W_2^2(\nu,\bar \pi)\le\frac{2}{\laffls(\pi)}H(\nu\mid\bar\pi).
\end{equation}
Let $\bar \rho_t = (S_\pi)_\sharp \rho_t$ be the solution of \cref{eq:intro-sde} with initial distribution $(S_\pi)_\sharp \rho_0$ and target $\bar \pi = (S_\pi)_\sharp \pi$, and similarly $\tilde \rho_t$ be the solution with initial and target distributions $A_\sharp \rho_0, A_\sharp \pi$. Further denote $\bar C_t = \Cov(\bar \rho_t),\, \tilde C_t = \Cov(\tilde \rho_t)$.

    \textit{(i).} By assumption, finite initial relative entropy and Talagrand's inequality gives finite second moments of $\rho_0$. Applying \Cref{thm:wellposed} gives a strong solution of \cref{eq:intro-sde}. 
    
    We first work in the minimal-conditioning coordinates. The log-Sobolev inequality for $\tilde \pi$ gives that if $\tilde C_t \succeq c I$ for some $c>0$, then $-\dot H_t \ge 2 \tilde \lambda_{\rm LS} c H_t$. Combining \cref{eq:entropy-cov-floor} and \Cref{lem:smooth-marginals}, we get that 
    \[\tilde C_t \succeq c_0 I,\quad c_0 \coloneqq \frac{e^{-2 H(\tilde \rho_0 \mid \tilde \pi)}}{e \tilde L} = {\tilde L^{-1}e^{-2 H_0-1}}>0.\]
    This gives the a-priori rate (i).

    \textit{(ii).} Changing coordinates, the above convergence and Talagrand's inequality implies that $W_2(\bar \rho_t, \bar \pi) \rightarrow 0$ as $t \rightarrow \infty$. In particular, $\bar C_t \rightarrow I$. Therefore, for any $\varepsilon>0$, $\bar C_t \succeq (1-\varepsilon) I$ for sufficiently large time, and the log-Sobolev inequality then gives that $-\dot H_t \ge 2 \laffls (1-\varepsilon) H_t$. Applying Gr\"onwall's inequality gives the desired asymptotic bound.

    \textit{(iii).} Let $\tilde \ell_t = \lambda_{\min}(\tilde C_t)$, which is absolutely continuous. \Cref{lem:relFishInfo} gives that the entropy decays as 
    \begin{equation*}
        -\dot H_t = \mathcal{I}_{\tilde C_t}(\tilde \rho_t \mid A_\sharp \pi) \ge 1-2\tilde L \tilde \ell_t.
    \end{equation*}
    Using $-\dot H_t \ge 2\tilde \lambda_{\rm LS} \tilde \ell_t H_t$, we get
    \begin{equation}\label{eq:dHtlogHt}
        -\frac{\dd{}}{\dd{t}} \left(H_t + \frac{\tilde L}{\tilde \lambda_{\rm LS}} \log H_t \right) \ge 1.
    \end{equation}
    
Using Talagrand's inequality \cref{eq:talagrand}, the minimum eigenvalue $\ell_t = \lambda_{\min}(\bar C_t)$ also satisfies
\begin{equation}\label{eq:entropy-near-equilibrium-floor}
 \ell_t
 \ge \bigl[1-W_2(\bar \rho_t,\bar \pi)\bigr]_+^2
 \ge \left[1-\sqrt{\frac{2H_t}{\laffls}}\right]_+^2.
\end{equation}
Now let us define $T_* = \inf\{t \ge 0 : H_t \le \laffls/8\}$, which is finite by \Cref{thm:sec1lsi}(i).
Since entropy is non-increasing, we get that
\begin{equation}\label{eq:gtdefinition}
    g_t\coloneqq \sqrt{\frac{2H_t}{\laffls}}\le\frac12
 \qquad \text{for all }t\ge T_*.
\end{equation}

We now bound $g_t$. Assume that $H_t > 0$ for all time without loss of generality, so that the function \(g_t\) is locally
absolutely continuous. Differentiating \cref{eq:gtdefinition}, then applying the log-Sobolev inequality and \eqref{eq:entropy-near-equilibrium-floor} yields
\[
 \dot g_t\le-\laffls\ell_tg_t
 \le-\laffls g_t(1-g_t)^2
 \qquad\text{for almost every }t\ge T_*\text{ with }H_t>0.
\]

It remains to bound the rate at which $g_t$ decays. Consider the function
\[
 F(g) \coloneqq \log\frac{g}{1-g}+\frac{g}{1-g},
 \qquad 0<g<1.
\]
Since \(F'(g)=[g(1-g)^2]^{-1}\), one has
\(\frac{\mathrm d}{\mathrm dt}F(g_t)\le-\laffls\).
Moreover, \(F(1/2)=1\), \(F\) is monotonically increasing, and
\(F(g)\ge\log g\). Therefore, for $t \ge T_*$,
\[
 \log g_t
 \le F(g_t)
 \le F(g_{T_*})-\laffls(t-T_*)
 \le1-\laffls(t-T_*).
\]
In particular, $g_t$ decays as
\[
 g_t\le e^{1-\laffls(t-T_*)},
 \qquad t\ge T_*.
\]
This allows us to bound $\ell_t$. Given \(\varepsilon\in(0,1)\), define
\[
 T_\varepsilon \coloneqq T_*+\frac1{\laffls}\left(1 + \log 2 + \log\frac{1}{\varepsilon}\right).
\]
For every \(t\ge T_\varepsilon\), we then have \(g_t\le\varepsilon/2\),
and \eqref{eq:entropy-near-equilibrium-floor} gives the improved covariance lower bound
\[
 \ell_t\ge(1-g_t)^2
 \ge(1-\varepsilon/2)^2
 \ge1-\varepsilon.
\]
It remains to upper bound $T_*$. Integrating \cref{eq:dHtlogHt} gives
\begin{equation*}
     H_t + \kappa_{\rm LS, aff} \log H_t \le -t + H_0 + \kappa_{\rm LS, aff} \log H_0.
\end{equation*}
By entropy dissipation and since $h + \kappa \log h$ is increasing in $h$, $T_*$ is upper bounded:
\begin{equation*}
    T_* \le \left[H_0 + \kappa_{\rm LS, aff} \log \frac{8H_0}{\laffls} - \frac{\laffls}{8}\right]_+.
\end{equation*}
This gives the upper bound for $T_\varepsilon$ in \Cref{thm:sec1lsi}(iii). The lower bound $C_t \succeq (1-\varepsilon) \Sigma_\pi$ follows from a change of variables, and the improved dissipation of $H_t$ for $t \ge T_\varepsilon$ then follows from the log-Sobolev inequality.
\end{proof}
\begin{remark}
    The a-priori bound in \Cref{thm:sec1lsi}(i) cannot be directly improved using \Cref{lem:entropy-cov-floor}. For example, for the standard 1-dimensional Gaussian target, $M_{N(0,1)} = 1/\sqrt{2\pi}$, and the lower bound \cref{eq:entropy-cov-floor} gives $c_0 \le e^{-1}$, so the covariance lower bound is loose by a constant factor $e$.
\end{remark}

\begin{remark}
    The same proof also shows that for $t \ge T_\varepsilon$, the covariance satisfies the two-sided bound
    \[(1-\varepsilon/2)^2 \Sigma_\pi \preceq C_t \preceq (1+\varepsilon/2)^2 \Sigma_\pi.\]
\end{remark}

The proof of \Cref{thm:sec1lsi} uses affine invariance to work in appropriate coordinates, in particular the minimal-conditioning and the covariance-normalized coordinates, which can be different in general. Indeed, the rate in part (i) can be found in using any coordinates by the affine invariance of relative entropy, with the rate constant maximized at $\kappa_{\rm aff}^{-1}$. 

The warmup bound on $T_\varepsilon$ in part (iii) utilizes both coordinates, with the initial warmup rate to $T_*$ given using $\tilde \pi$. After this time, the covariance preconditioning of \eqref{eq:intro-sde} is approximately $\Sigma_\pi$, supporting the interpretation of using the current covariance to approximate the target covariance, and using the regularity of $\bar \pi$. Furthermore, the rates and warmup times are all affine invariant.

\subsection{$\chi^2$ decay under Poincar\'e}
We now show an analogous result for $\chi^2$ divergence under a Poincar\'e inequality. In the following proposition, we provide a-priori and asymptotic rates under the Poincar\'e inequality similar to \Cref{thm:sec1lsi}(i-ii), as well as the warmup and improved rate estimates claimed in \Cref{thm:sec1poincare}.

\begin{proposition}\label{prop:poincare}
    Under the assumptions of \Cref{thm:sec1poincare}, the following holds:
    \begin{enumerate}[(i).]
        \item The $\chi^2$ divergence $R_t = \chi^2(\rho_t \mid \pi)$ satisfies the a-priori rate
        \begin{equation*}
            R_t\le R_0\exp(
             -\frac{2}
             {e \kappa_{\rm P,aff}(1+R_0)^{2}}t),
             \qquad t\ge0;
        \end{equation*}
        \item The asymptotic rate satisfies
        \begin{equation*}
            \limsup_{t\to\infty}\frac1t\log R_t
 \le-2\bar \lambda_{\rm P};
        \end{equation*}
        \item For any $\varepsilon \in (0,1)$, there exists a time $T_\varepsilon \ge0$, satisfying
\begin{equation*}
 T_\varepsilon
 \le H_0 + \kappa_{\rm P,aff} \log \left(\frac{16 R_0}{\bar \lambda_{\rm P}}\right)_+ + \frac1{\bar \lambda_{\rm P}}\log\frac{1}{\varepsilon},
\end{equation*}
such that for every \(t\ge T_\varepsilon\), the improved covariance lower bound and rates hold:
\[
 C_t\succeq(1-\varepsilon)\Sigma_\pi,
 \qquad
 R_t\le R_{T_\varepsilon}
 e^{-2(1-\varepsilon)\bar \lambda_{\rm P}(t-T_\varepsilon)}.
\]
    \end{enumerate}
\end{proposition}

\begin{proof}[Proof of \Cref{prop:poincare} and \Cref{thm:sec1poincare}]
Under the Poincar\'e inequality, $\bar \pi$ has finite 4th moment, and H\"older's inequality gives that $\bar \rho_0$ has finite second moment. Furthermore,  $H_0 \le \log (1+R_0)<\infty$, so \cref{eq:intro-sde} has a strong solution.

    \textit{(i).} Noting that $\chi^2 (\tilde \rho_t \mid \tilde \pi) = \chi^2 (\rho_t \mid \pi)$, applying the Poincar\'e inequality with minimal-conditioning gives
    \begin{equation}\label{eq:poincareRBound}
        -\dot R_t \ge 2\tilde \lambda_{\rm P} \lambda_{\min}(\tilde C_t) R_t.
    \end{equation}
    Furthermore, \Cref{lem:entropy-cov-floor} and entropy decay give that the covariance is lower bounded uniformly in time as $\tilde C_t \succeq c_0 I$ where 
    \begin{equation*}
        c_0 \ge \frac{1}{e\tilde L (1+R_0)^2},
    \end{equation*}
    where we used $H_t \le \log(1+R_t)$. Combining the two inequalities and using Gr\"onwall shows (i).
    
    \textit{(ii).} Now consider the normalized coordinates, and let $\ell_t = \lambda_{\min}(\bar C_t)$. We require an improved covariance lower bound when $R_t$ is small. Fix \(t\ge0\) and a unit vector \(\theta\in\mathbb R^d\). Let $m = \int \theta^\top x \dd{\bar \rho_t(x)}$, $f(x) = (\theta^\top x - m)^2$, and $u_t= \mathrm{d}\bar\rho_t / \mathrm{d}\bar\pi$.
Applying the Poincar\'e inequality for $\bar \pi$ to \(f\), we get
\[
 \int [f-(1+m^2)]^2\dd{\bar\pi}
 \le \frac1{\laffp}\int|\nabla f|^2\dd{\bar\pi}
 =\frac4{\laffp}(1+m^2).
\]
Applying a change of measure and noting that $\int f \dd{\bar\pi} = 1+m^2$,
\begin{align*}
 \theta^\top \bar C_t \theta
 &=\int f(x)\dd{\bar \rho_t(x)}\\
 &=1+m^2
   +\int (u_t(x)-1)[f(x)-(1+m^2)]\dd{\bar \pi(x)}\\
 &\ge 1+m^2
   -\sqrt{R_t}
    \left[
      \int\bigl(f(x)-(1+m^2)\bigr)^2\dd{\bar \pi(x)}
    \right]^{1/2}\\
 &\ge 1+m^2
   -2\sqrt{\frac{R_t}{\laffp}}\sqrt{1+m^2}.
\end{align*}
    
    Infimizing over unit $\theta$ and applying an elementary comparison gives
    \begin{equation}\label{eq:elltboundChi2}
        \ell_t \ge 1 - 2\sqrt{\frac{R_t}{\laffp}}.
    \end{equation}
    Since $R_t \rightarrow 0$ from (i), the lower bound for $\ell_t$ improves to 1, and \cref{eq:poincareRBound} gives the desired asymptotic rate. 

    \textit{(iii).} Let $T_* = \inf \{t \ge 0 : R_{t} \le \laffp/16\}$, which is finite by (i). Define
    \begin{equation*}
        g_t \coloneqq 2\sqrt{\frac{R_t}{\laffp}}.
    \end{equation*}
    If $R_t \le \laffp/16$, then $g_t \le 1/2$. Furthermore, \cref{eq:poincareRBound} gives $\chi^2$ dissipation, therefore $g_t \le 1/2$ for all $t \ge T_*$. Applying chain rule gives
    \begin{equation*}
        \dot g_t \le -\laffp g_t(1-g_t).
    \end{equation*}
    Comparing with the logistic equation and using $g_{T_*} \le 1/2$, we obtain the decay
    \begin{equation*}
        g_t \le \frac{1}{1 + e^{\laffp(t-T_*)}} \le e^{- \laffp(t - T_*)},\quad t \ge T_*.
    \end{equation*}
    Given \(\varepsilon\in(0,1)\), define
    \[
     T_\varepsilon \coloneqq T_*+\frac1{\laffp} \log\frac{1}{\varepsilon}.
    \]
    For every \(t\ge T_\varepsilon\), we have \(g_t\le\varepsilon\),
    therefore $\ell_t
     \ge1-\varepsilon$ by \eqref{eq:elltboundChi2}. It now remains to upper bound $T_*$. By \cref{eq:poincareRBound} and \Cref{lem:relFishInfo},
    \begin{equation}\label{eq:HlogRtBound}
        -\frac{\dd{}}{\dd{t}} \left(H_t + \kappa_{\rm P,aff} \log R_t \right) \ge 1.
    \end{equation}
    Integrating gives
    \begin{equation*}
        R_t \le R_0 \exp \left[-\kappa_{\rm P,aff}^{-1} (t - H_0)_+\right],\quad \text{hence}\quad T_* \le H_0 + \kappa_{\rm P,aff} \log\left(\frac{16 R_0}{\laffp}\right)_+.
    \end{equation*}
    The improved rates in \Cref{thm:sec1poincare} for $t \ge T_\varepsilon$ follow similarly to the previous proof.
\end{proof}

\subsection{Application: bounded perturbations and log-concave targets}
\label{sec-application-log-concave-perturbation}
We now give two classes of targets that \Cref{thm:sec1lsi,thm:sec1poincare} can be applied for respectively. The first applies to bounded perturbations of target distributions with positive log-Sobolev constant, which includes strongly log-concave distributions. 

The Holley--Stroock perturbation principle states the following \cite{HolleyStroock1987}. Let $\pi$ and $\mu$ be two probability densities, with $\mu$ satisfying a log-Sobolev inequality. If $\pi = Z^{-1} e^{-\psi} \mu$ is a bounded perturbation, i.e. $\osc(\psi) \coloneqq \sup \psi - \inf \psi \le B$, then $\lambda_{\rm LS} (\pi) \ge e^{-B} \lambda_{\rm LS}(\mu)$. A similar perturbation principle also holds for the affine invariant log-Sobolev constant. Let $S_\mu$ be the normalizing map for $\mu$, and $\bar \mu = (S_\mu)_\sharp \mu$. Then, $(S_\mu)_\sharp \pi = Z^{-1} e^{-\psi \circ S_\mu^{-1}} \bar \mu$, and Holley--Stroock gives  $\lambda_{\mathrm{LS}}((S_\mu)_\sharp\pi) \ge e^{-B} \lambda_{\mathrm{LS}}(\bar \mu) = e^{-B} \laffls(\mu)$. Since $C((S_\mu)_\sharp \pi) \succeq e^{-B} \Id$, further normalizing gives the affine invariant perturbation inequality
\begin{equation}
\label{eq:bounded-perturbation-affine-lsi}
 \laffls(\pi)\ge e^{-2B}\laffls(\mu).
\end{equation} 

To apply this to the rates in \Cref{thm:sec1lsi}, suppose that $\pi \propto e^{-\psi} \mu$ is a bounded $C^2$ perturbation of $\mu \propto e^{-W}$, where $W \in C^2$ satisfying
\begin{equation*}
    \alpha \Sigma_\mu^{-1} \preceq \nabla^2 W \preceq L \Sigma_\mu^{-1}
\end{equation*}
for some $\alpha>0$, and $L = \bar L (\mu)$. The Bakry--\'Emery criterion then gives $\laffls(\mu) \ge \alpha$ \cite{BakryEmery1985}. If $\psi$ satisfies
\[
 \osc(\psi)\le B,
 \qquad
 \sup_x\left\|\Sigma_\mu^{1/2}\nabla^2\psi(x)
                   \Sigma_\mu^{1/2}\right\|_{\rm op}\le K,
\]
then the affine invariant constants of $\pi$ are bounded by 
\begin{equation*}
    \laffls(\pi)\ge\alpha e^{-2B},
 \qquad \laffsm(\pi)\le e^B(\bar L(\mu)+K),
\end{equation*}
allowing \Cref{thm:sec1lsi} to apply. These rates are also independent of dimension.

For log-concave targets, the a-priori rate of \Cref{prop:poincare} can be applied independently of the dimension and the Lipschitz constant. Using the affine invariant bound in \Cref{cor:entropyboundaffinv} along with the preceding remark $M_{\pi}^{\rm aff} \le 1$, log-concave targets enjoy the a-priori rate
\begin{equation*}
    R_t\le R_0\exp(-\frac{\laffp(\pi)}{\pi e  (1+R_0)^2}t).
\end{equation*}

It was recently shown in \cite{bizeul2026presenting,song20261} that the KLS conjecture holds: there exists a dimension-free universal constant $C>0$ such that, for all isotropic log-concave distributions $\mu$ in $d \ge 1$ dimensions, the Poincar\'e constant is positive and uniformly lower bounded as
\begin{equation*}
    \inf \{\lambda_{\rm P}(\mu) \mid \mu \text{ log-concave},\, \Cov(\mu) = I_d\}  \ge C.
\end{equation*}
The following specialization of \Cref{prop:poincare} then holds, independently of the normalized Lipschitz constant of $\nabla V$.

\begin{corollary}
    Suppose that $\pi$ is log-concave and satisfies the assumptions of \Cref{thm:sec1poincare}. There is a universal constant $C>0$ independent of $\pi$ such that
    \begin{equation*}
        R_t \le R_0 \exp(-\frac{C t}{ \pi e (1+R_0)^2}).
    \end{equation*}
\end{corollary}

\section{Propagation of chaos}\label{sec:chaos}
The previous section provides quantitative rates for the convergence of the covariance preconditioned Langevin dynamics \cref{eq:intro-sde}. In this section, we provide quantitative propagation of chaos for the corrected affine invariant interacting ensemble dynamics \cref{eq:intro-ensemble}, which we recall are
\begin{equation}\label{eq:finite-ensemble}
 \dd{X_t^{i,J}}
 =-C_t^J\nabla V(X_t^{i,J})\dd{t}
 +\frac{d+1}{J}(X_t^{i,J}-m_t^J)\dd{t}
 +\sqrt{2C_t^J}\dd{W_t^i},
 \quad i=1,...,J.
\end{equation}

This will allow us to obtain quantitative convergence rates for the finite ensemble dynamics, in terms of previous functional inequalities and the number of particles. We will assume that $V$ satisfies the following Lipschitz gradient and quadratic growth assumption. This assumption is similar to \cite[Asm. H]{Vaes2024}.
\color{black}
\begin{assumption}
\label{ass:vaes}
The potential \(V\in C^2(\R^d)\) satisfies the following: there is a constant \(c\) such that \(U\coloneqq V+c\ge1\), and there exist constants 
\(\underline c, \bar c,L>0\) such that for every \(x\in\R^d\),
\[
 \underline c (1+|x|^2)\le U(x)\le \bar c (1+|x|^2),
 \qquad
 \|\nabla^2U(x)\|_{\rm op}\le L.
\]
\end{assumption}

We will utilize a synchronous coupling argument, set up as follows. For a suitable initial distribution $\rho_0$, let $\rho_t^J$ be the distribution of $(X_t^{i,J})_{i=1}^J$ under the corrected dynamics \cref{eq:finite-ensemble}, and let $\rho_t$ be the solution of the mean-field dynamics \cref{eq:intro-sde}. For $J$ particles, fix $J$ independent Brownian motions $W_t^i$. We couple to \cref{eq:finite-ensemble} a system of mean-field diffusions
\begin{equation}\label{eq:mf-ensemble}
    \dd{\bar X_t^i} = -C_t\nabla V(\bar X_t^i) \dd{t} + \sqrt{2 C_t} \dd{W_t^i},\quad C_t = \Cov(\rho_t),\quad  i=1,...,J.
\end{equation}
The diffusions are driven by the same Brownian motions and have the same initialization, where $\bar X_0^i = X_0^{i,J}$ are i.i.d.\ samples from $\rho_0$ for $i=1,...,J$. We note that the number of particles should satisfy $J > d+1$ in order for the finite ensemble dynamics to be ergodic \cite{GNR2020,tan2026geometric}. 

In order to measure the finite ensemble error, we consider the errors in a fixed number of marginals. We normalize with respect to the target's covariance, so that the rates are affine invariant. Define the averaged Wasserstein distance \(W_{2,\Sigma_\pi^{-1}}^{(k)}\) over \((\R^d)^k\),
\[
 W_{2,\Sigma_\pi^{-1}}^{(k)}(\mu,\nu)^2
 \coloneqq \inf_{\gamma\in\Gamma(\mu,\nu)}
 \frac1k\int\sum_{\ell=1}^k
 |x_\ell-y_\ell|_{\Sigma_\pi^{-1}}^2\dd{\gamma(x,y)}.
\]
Here $\Gamma(\mu,\nu)$ denotes the set of couplings between the $dk$-dimensional measures $\mu,\nu$. In particular,
\(W_{2,\Sigma_\pi^{-1}}^{(k)}(\mu^{\otimes k},\nu^{\otimes k}) =W_{2,\Sigma_\pi^{-1}}(\mu,\nu)\).

Our first result is the explicit extension of the note by Vaes, showing \textit{pathwise} propagation of chaos. The proof of this result follows the stopping time argument of \cite{Vaes2024}, with a mild simplification using the uniform covariance lower bound for the mean field limit. 

\begin{proposition}\label{prop:finitePropChaos}
    Suppose that $\pi \in \mathcal{P}_2$, and the normalized potential $\bar V$ satisfies \Cref{ass:vaes}. Suppose further that $\rho_0 \in \mathcal{P}_8$, $H(\rho_0 \mid \pi) < \infty$. For any $0 < T < \infty$, there exists a constant $K_T^{\rm aff}<\infty$ such that for the systems \cref{eq:finite-ensemble,eq:mf-ensemble}, the coupling estimate holds for $J>d+1$,
    \begin{equation}
    \label{eq:ensemble-poc-rate}
            \E\left[\sup_{0\le t\le T}
            |X_t^{i,J}-\bar X_t^i|_{\Sigma_\pi^{-1}}^2\right]
            \le K_T^{\rm aff}J^{-1},
            \qquad i=1,...,J.
    \end{equation}
    The constant $K_T^{\rm aff}$ depends only on \(T\), \(d\), the growth and regularity constants \(\underline c ,\bar c ,L\) of \(\bar V\), \(H(\rho_0\mid\pi)\), and
    the 8th moment of $(S_\pi)_\sharp \rho_0$. In particular,  $K_T^{\rm aff}$ is affine invariant. 
    
    Furthermore, for $1 \le k \le J$, the marginals
    \(\rho_t^{J,(k)}=\law(X_t^{1,J},\ldots,X_t^{k,J})\) satisfy
    \begin{equation}
    \label{eq:ensemble-poc-marginal-rate}
    \sup_{0\le t\le T}
     W_{2,\Sigma_\pi^{-1}}^{(k)}\!\left(
     \rho_t^{J,(k)},\rho_t^{\otimes k}\right)^2
     \le K_T^{\rm aff}J^{-1}.
    \end{equation}
\end{proposition}
\begin{proof}[Proof sketch]
    Since the mean field covariance under the dynamics \cref{eq:mf-ensemble} is uniformly lower bounded, the difference in drift and diffusions can be bounded in terms of the difference in covariance. The rest of the argument follows similarly to \cite{Vaes2024}, using a stopping time argument to control large deviations in particles. The full proof can be found in Appendix \ref{appssec:momentsExcursion} and \ref{appssec:finitePropChaos}.
\end{proof}
This result can be combined with \Cref{thm:sec1lsi} or \Cref{thm:sec1poincare} under appropriate assumptions, using the triangle inequality. This yields bounds on $ W_{2,\Sigma_\pi^{-1}}^{(k)}(\rho_T^{J,(k)},\pi^{\otimes k})$ for any finite $T$, consisting of a term exponentially decaying in $T$, and an empirical approximation term that is $\mathcal{O}(J^{-1/2})$ but with constant depending on $T$. 

% \color{blue}
\begin{corollary}\label{cor:triangleIneq}
    Suppose the assumptions of \Cref{prop:finitePropChaos} hold. Suppose further that $T \in (0,\infty)$, $J > d+1$ and $1 \le k \le J$, and let $K_T^{\rm aff}$ be the constant from \Cref{prop:finitePropChaos} that is independent of $k,J$. Let $\rho_t^{J,(k)} = \mathrm{Law}(X_t^{1,J},...,X_t^{k,J})$ be the marginal distribution under the ensemble dynamics \cref{eq:finite-ensemble}. The finite ensemble errors satisfy the following.
    \begin{enumerate}[(i).]
        \item If $\pi$ also satisfies the assumptions of \Cref{thm:sec1lsi}, then
        \begin{equation}\label{eq:propchaosLSI}
            W_{2, \Sigma_\pi^{-1}}^{(k)}\left(\rho_T^{J,(k)}, \pi^{\otimes k} \right) \le \sqrt{\frac{K_T^{\rm aff}}{J}} + \sqrt{\frac{2H_0}{\laffls}}\exp(-\kappa_{\rm LS,aff}^{-1} e^{-2H_0-1} T).
        \end{equation}
        \item If $\pi$ also satisfies the assumptions of \Cref{thm:sec1poincare}, then
        \begin{equation}\label{eq:propchaosPoincare}
            W_{2, \Sigma_\pi^{-1}}^{(k)}\left(\rho_T^{J,(k)}, \pi^{\otimes k} \right) \le \sqrt{\frac{K_T^{\rm aff}}{J}} + \sqrt{\frac{2R_0}{\laffp}}\exp(-\kappa_{\rm P,aff}^{-1} e^{-1}(1+R_0)^{-2}{T}).
        \end{equation}
    \end{enumerate}
\end{corollary}
These rates follow from combining the finite time propagation of chaos \cref{eq:ensemble-poc-marginal-rate}, and the a-priori rates \Cref{thm:sec1lsi}(i) or \Cref{prop:poincare}(i) for convergence of the mean field dynamics. The proof of this result is given in \Cref{appsec:proofTriangle}, and follows from converting the rates from relative entropy or $\chi^2$ to Wasserstein distance using the functional inequalities. 
\color{black}

\subsection{Uniform-in-time result for Gaussians}
For Gaussian distributions, the mean field equation \cref{eq:intro-sde} has a closed-form update for the mean and variance. By comparing with this update, we can obtain a uniform-in-time estimate for \textit{pointwise} propagation of chaos. We first present the result below for the standard Gaussian target $\pi = N(0, I)$, which controls the difference between the finite ensemble empirical covariance and the mean field covariance. 

\begin{proposition}\label{prop:gaussianPropChaos}
    Let the target be $\pi = N(0,I)$, and initialization be $\rho_0 = N(m_0, C_0)$ with $C_0 \succ 0$. Initialize the corrected ensemble and mean-field dynamics \cref{eq:finite-ensemble,eq:mf-ensemble} with i.i.d.\ samples from $\rho_0$. Let $S_t$ be the empirical covariance of the corrected ensemble dynamics, and let $C_t = C(\rho_t)$ be the covariance of the mean field dynamics. There exists $J_* = J_*(d)$ such that for every $J > J_*$, $S_t$ is positive for all $t \ge 0$ almost surely. Furthermore, there exists a constant $K = K(d, \|C_0\|_{\rm op}, \|C_0^{-1}\|_{\rm op})<\infty$ such that the uniform-in-time covariance error bounds hold:
    \begin{subequations}\label{eq:gaussianErrors}
        \begin{align}
            \sup_{t\ge0}\E\|S_t^{-1}-C_t^{-1}\|_{\mathrm F}^4&\le\frac K{J^2},
 \label{eq:gaussian-inverse-covariance-error}\\
 \sup_{t\ge0}\E\|S_t-C_t\|_{\mathrm F}^2&\le\frac KJ.
 \label{eq:gaussian-covariance-error}
        \end{align}
    \end{subequations}
    For a synchronous coupling, the following uniform bound holds, where $K$ below depends further on $|m_0|$,
    \begin{equation}
    \label{eq:gaussian-uniform-chaos-standard}
     \sup_{t\ge0}\frac1J\sum_{i=1}^J
     \E|X_t^{i,J}-\bar X_t^i|^2\le\frac KJ.
    \end{equation}
    In particular, for every \(1\le k\le J\),
    \[
     \sup_{t\ge0}W_{2,\Id}^{(k)}\!\left(
     \law(X_t^{1,J},\ldots,X_t^{k,J}),\rho_t^{\otimes k}\right)^2
     \le\frac KJ.
    \]
\end{proposition}
\begin{proof}[Proof sketch]
    At initialization, the moment bounds on $S_t^{-1} - C_t^{-1}$ and $S_t - C_t$ hold for sufficiently large $J$ using a random matrix argument. This can then be extended to all time using It\^o's formula applied to $S_t^{-1} - C_t^{-1}$. The coupling bound then follows using a stopping time argument to control large deviations of the empirical mean and covariance.
    
    The covariance bound \cref{eq:gaussianErrors} and coupling bound \cref{eq:gaussian-uniform-chaos-standard} are detailed in Appendix \ref{appsec:gaussianCovErr} and Appendix \ref{appsec:gaussianPathErr} respectively.
\end{proof}

The proof of \Cref{thm:gaussian-uniform-chaos} now follows using the triangle inequality, and a closed form evolution for the mean and covariance.
\begin{proof}[Proof of Theorem \ref{thm:gaussian-uniform-chaos}]
    The uniform in time bound \cref{eq:uniformPropChaosGaussian} follows directly from \Cref{prop:gaussianPropChaos} and a change of variables. To show \cref{eq:triangleGaussian}, we utilize the closed form evolutions for mean field dynamics $\bar \rho_t$. Let \(\bar m_t\) and \(\bar C_t\) denote the mean and covariance of $\bar \rho_t$. Then $\bar \rho_t = N(\bar m_t, \bar C_t)$, satisfying 
    \[
     \bar C_t^{-1}=\Id+e^{-2t}(\bar C_0^{-1}-\Id),
     \qquad
     \bar m_t=e^{-t}
     \left[\bar C_0+(\Id-\bar C_0)e^{-2t}\right]^{-1/2}\bar m_0.
    \] 
    Defining $\alpha_0 \coloneqq \lambda_{\min}(\bar C_0)$, we obtain the following decay:
    \[
     \|\bar m_t\|^2
     \le\max\{1,\alpha_0^{-1}\}\|\bar m_0\|^2e^{-2t},
     \qquad
     \|\bar C_t^{1/2}-\Id\|_{\rm F}^2
     \le\frac{\|\bar C_0-\Id\|_{\rm F}^2}
              {\min\{1,\alpha_0\}^2}e^{-4t}.
    \]
    Since $\bar \pi = N(0,I)$, the covariances commute and the Wasserstein distance can be written as
    \begin{equation*}
        W_2(\bar \rho_t, \bar \pi)^2 = \|\bar m_t\|^2 + \|\bar C_t^{1/2}-\Id\|_{\rm F}^2 \le A_0^2 e^{-2t},
    \end{equation*}
    for some constant $A_0$ depending on $\|\bar m_0\|, \|\bar C_0-I\|$, and $\alpha_0$. The triangle inequality gives the desired bound
    \begin{equation*}
        W_{2,\Sigma_\pi^{-1}}^{(k)}\left(
 \rho_t^{J,(k)},\pi^{\otimes k}\right)
 \le W_{2,\Sigma_\pi^{-1}}^{(k)}\left(
 \rho_t^{J,(k)},\rho_t^{\otimes k}\right) + W_{2, I}\left(\bar \rho_t, \bar \pi\right) \le \sqrt{\frac KJ}+A_0e^{-t}.
    \end{equation*}
\end{proof}
\color{black}

\section{Discussion}
\label{sec-discussion}
We develop a principled affine-invariant convergence theory for the covariance-preconditioned mean-field Langevin dynamics \cref{eq:intro-sde} that applies well beyond Gaussian targets: it requires only a Lipschitz gradient, a finite initial divergence, and a log-Sobolev or Poincar\'e inequality for the covariance-normalized target. Under these assumptions, \Cref{thm:wellposed} shows that the covariance is uniformly positive. \Cref{thm:sec1lsi,thm:sec1poincare} then show that convergence occurs in two phases. The first is an initial rate, governed by the best affine condition number $\kappa_{\rm aff}$. The second is an explicit warmup time, after which the rate becomes that of Langevin dynamics preconditioned by the unknown target covariance $\Sigma_\pi$. This shows that the adaptive preconditioning provably learns the target covariance, with the warmup time being the price of this adaptivity, with no analogue for a fixed preconditioner. Through propagation of chaos, these estimates carry over to the corrected finite-ensemble dynamics \cref{eq:finite-ensemble} on finite time horizons, and uniformly in time for Gaussian targets and initializations.

The Gaussian example in Appendix~\ref{sec:sharpness} shows that the warmup bounds are sharp up to a factor of $2$ in one dimension. Moreover, the companion note \cite{lai2026covariance} shows that the linear dependence on $\kappa_{\rm aff}$ is sharp. A limitation of these examples is the dimension dependence: for product Gaussians, the initial relative entropy grows linearly in $d$, while the covariance warms up at the one-dimensional rate, meaning our bounds are loose by a factor of order $d$. Since the proof of \Cref{lem:entropy-cov-floor} uses only one-dimensional marginal entropies, which stay bounded in such examples, one possible remedy could be tracking these quantities along the flow.

Uniform-in-time propagation of chaos beyond Gaussian targets remains open. As in \cite{Vaes2024}, our finite-time constants come from Gr\"onwall's inequality and grow exponentially in $T$. Uniform-in-time results are known for mean-field Langevin systems with fixed diffusion and convex energy \cite{ChenRenWang2025}, and sharp rates for McKean--Vlasov equations hold under drift monotonicity \cite{ArneseLacker2026}. Extending such arguments to the covariance-dependent diffusion $\sqrt{2C_t}$ is a natural next step.

Finally, practical algorithms also require a discrete-time analysis of the finite ensemble. The empirical covariance makes the drift non-Lipschitz, calling for modified schemes such as taming \cite{tan2026geometric}. Combining such discretization estimates with uniform-in-time propagation of chaos and our mean-field rates could give complexity bounds for affine-invariant ensemble Langevin samplers that depend on the target only through affine-invariant quantities.

\appendix
\section{Technical lemmas}

The following lemma bounds the sliced density in terms of the Lipschitz constant of $\nabla V$. Note that equality holds in the following bound for isotropic Gaussians. 
\begin{lemma}
\label{lem:smooth-marginals}
If \(\nabla V\) is globally \(L\)-Lipschitz for some \(L>0\), then
\begin{equation}
\label{eq:smooth-marginal-bound}
    M_\pi=\sup_{|\theta|=1}\|p_{\pi,\theta}\|_{L^\infty(\R)}\le\sqrt{\frac{L}{2\pi}}.
\end{equation}
\end{lemma}

\begin{proof}
Let \(f=Z^{-1}e^{-V}\) be the normalized density of $\pi$. Fix a unit vector \(\theta\), then $\theta^*_\sharp \pi$ has density \(p_{\pi,\theta}(r)=\int_{\theta^\perp}f(r\theta+y)\dd{y}\). Furthermore, for every \(h\in\R\) and \(y\in\theta^\perp\), 
\[
 V((r+h)\theta+y)
 \le V(r\theta+y)+h\theta\cdot\nabla V(r\theta+y)+\frac L2h^2.
\]
Therefore, for any $r \in \R$,
\begin{align*}
 1=\int_\R p_{\pi,\theta}(r+h) \dd{h}
 &\ge \int_{\theta^\perp}f(r\theta+y)
       \int_\R
       e^{-h\theta\cdot\nabla V(r\theta+y)-Lh^2/2}\dd{h}\dd{y} \\
 &\ge \sqrt{\frac{2\pi}{L}}\int_{\theta^\perp}f(r\theta+y)\dd{y}
 =\sqrt{\frac{2\pi}{L}}\,p_{\pi,\theta}(r).
\end{align*}
Taking the supremum over \(r\) and \(\theta\) proves the claim.
\end{proof}

\subsection{Weighted relative Fisher information bound}\label{appsec:relFishInfo}
We prove the following technical estimate used in the proofs of \Cref{thm:sec1lsi,thm:sec1poincare}. It is related to the fact that the (unweighted) Fisher information matrix is greater than the inverse covariance as matrices \cite{kagan1999relation}.

\begin{lemma}\label{lem:relFishInfo}
    Suppose that $\rho \in \mathcal{P}_2$ has Lebesgue density $p$, the target $\pi \propto \exp(-V)$ satisfies $\nabla V$ being $L$-Lipschitz, and let $\ell = \lambda_{\min}(C(\rho)) > 0$. Then the weighted relative Fisher information satisfies
    \begin{equation*}
        \mathcal{I}_{C(\rho)}(\rho \mid\pi) \ge 1 - 2L\ell.
    \end{equation*}
\end{lemma}
\begin{proof}[Proof of Lemma \ref{lem:relFishInfo}]
    Assume $\mathcal{I}(\rho \mid \pi)<\infty$, otherwise the bound holds trivially. Let $v$ be any unit eigenvector of $C(\rho)$ corresponding to the smallest eigenvalue $\ell$. Then for any $w \in \R^d$, it holds that $\|w\|_{C(\rho)}^2 \ge \ell \|w\|^2  \ge \ell (v^\top w)^2$. The weighted relative Fisher information can be written as 
    \begin{align*}
        \mathcal{I}_{C(\rho)}(\rho \mid \pi) &\ge \ell \int (v^\top \nabla \log \frac{\rho}{\pi})^2 \dd{\rho}\\
        &= \ell \int (\partial_v \log p + \partial_v V)^2 p\dd{x}\\
        &\ge \ell \left(\int (\partial_v \log p)^2 p\dd{x} + 2 \int (\partial_v \log p) (\partial_v V) p\dd{x}\right).
    \end{align*}
    The first term in the parentheses can be lower bounded by $\ell^{-1}$ by \cite{kagan1999relation}, replicated here. Let $z = v^\top(x - m(\rho))$. The partial derivative satisfies
    \begin{equation}
        \int z \partial_v \log p \dd{\rho} = \int z \partial_v p \dd{x} = -\int p \dd{x} = -1, \label{eq:interIneq}
    \end{equation}
    where integration by parts is valid since $\rho$ has finite second moments,
    \begin{equation*}
        \int |\nabla \log p|^2 \dd{\rho} \le 2 \mathcal{I}(\rho \mid \pi) + 2 \int |\nabla V|^2 \dd{\rho}<\infty.
    \end{equation*}
    Squaring \cref{eq:interIneq} yields
    \begin{equation*}
        1 = \left(\int z \partial_v \log p \dd{\rho}\right)^2 \le \left(\int z^2 \dd{\rho}\right)\left(
        \int (\partial_v \log p)^2 \dd{\rho}\right) \le \ell \int (\partial_v \log p)^2 \dd{\rho}.
    \end{equation*}
    Integrating the second term by parts also yields
    \begin{equation}\label{eq:dvBound}
        \int \partial_v V \partial_v p \dd{x} = -\int \partial_{vv}V p \dd{x} \ge -L,
    \end{equation}
    where $|\partial_{vv}V| \le L$ a.e.\ by assumption. Combining yields the desired inequality.
\end{proof}

\subsection{Existence of optimal affine map}

\begin{lemma}\label{applem:affcondnum}
    Assume that $V \in C^1$ has Lipschitz gradient, and $\pi \propto \exp(-V)$ satisfies LSI or Poincar\'e inequality respectively. Then the affine invariant condition numbers satisfy $\kappa_{\rm LS, aff}, \kappa_{\rm P, aff} \ge 1$. Furthermore, there exist (possibly different) invertible linear maps $A$ such that the infimum is obtained.
\end{lemma}

    \begin{proof}
Let $\lambda$ denote either $\lambda_{\rm LS}$ or $\lambda_{\rm P}$,
and assume that $\pi$ satisfies the corresponding functional inequality. Given an invertible linear transformation $A \in \mathrm{GL}(d)$, let $\pi_A\coloneqq A_\sharp\pi \propto \exp(-V_A)$, $L_A\coloneqq \operatorname{Lip}(\nabla V_A)$, and $\Sigma_A \coloneqq \Cov(\pi_A) = A\Sigma_\pi A^\top$. Since LSI implies the Poincar\'e inequality, $\lambda$ can be bounded by $\Sigma_A$:
\[
    \lambda(\pi_A)\le \lambda_{\rm P}(\pi_A)
    \le \frac{1}{\lambda_{\max}(\Sigma_A)}.
\]
Furthermore, applying \cref{eq:dvBound} with $\pi_A$, we get $L_A \ge \lambda_{\min}(\Sigma_A)^{-1}$. Therefore,
\begin{equation*}
    \kappa_{\rm aff} = \inf_A \frac{\mathrm{Lip}(\nabla V_A)}{\lambda(\pi_A)} \ge \inf_A \frac{\lambda_{\max}(\Sigma_A)}{\lambda_{\min}(\Sigma_A)} \ge 1.
\end{equation*}

We now show that an optimal $A$ exists. Without loss of generality, we can assume that $\Sigma_\pi = I$, so that $\Sigma_A=AA^\top$ and
\[
    K(A) \coloneqq \frac{\mathrm{Lip}(\nabla V_A)}{\lambda(\pi_A)} \ge \frac{\sigma_{\max}(A)^2}{\sigma_{\min}(A)^2}.
\]
Let $(A_n)_{n \ge 0}$ be a $K$-minimizing sequence. By scale invariance, we may rescale so that $\sigma_{\max}(A_n)=1$. Since $K(I) = \mathrm{Lip}(\nabla V)/\lambda(\pi)<\infty$ by assumption, we get that 
$\sigma_{\min}(A_n)$ is uniformly lower bounded. Since the set of invertible matrices bounded from above and below is compact, $(A_n)$ has a limit point $A_*\in{\rm GL}(d)$. Continuity of $K$ gives that $A_*$ attains the infimum $\kappa_{\rm aff}$.
\end{proof}
\begin{remark}
    The lower bound for $L \ge \lambda_{\min}(\Sigma)^{-1}$ when $V$ is $C^2$ is also known as the Cram\'er--Rao inequality, e.g. \cite[Lem. 2]{chewi2023entropic}.
\end{remark}

\section{Technical results for global well-posedness}\label{app:wellposed}
\subsection{Dissipation for fixed matrix preconditioning}
\label{sec:prescribed-covariance}
We first assume that that the matrix preconditioner is given and bounded, showing well-posedness of the preconditioned Langevin flow, as well as providing expressions for the derivative of the divergences and second moments. The proof follows standard SDE arguments. We let $\mathrm{Sym}_d$ denote the set of symmetric $d \times d$ matrices.

\begin{lemma}
\label{lem:frozen-energy}
Let \(0<T<\infty\), and let
\(A\in C([0,T];\mathrm{Sym}_d)\) satisfy
\(\underline a\Id\preceq A_t\preceq\bar a\Id\) for \(0\le t\le T\),
for some \(0<\underline a\le\bar a<\infty\).
Assume that \(\nabla V\) is globally Lipschitz and that
\(\rho_0\in\mathcal P_2(\R^d)\), \(\rho_0\ll\pi\), with
\(H(\rho_0\mid\pi)<\infty\).  Then the SDE
\begin{equation}\label{eq:MatrixSDEPath}
        \dd{Y_t^A}=-A_t\nabla V(Y_t^A)\dd{t}+\sqrt{2A_t}\dd{W_t},
        \qquad Y_0^A\sim\rho_0,
\end{equation}
has a unique strong solution on \([0,T]\).  Writing
\(\rho_t^A=\law(Y_t^A)\) and \(u_t^A=\mathrm{d}{\rho_t^A}/\mathrm{d}{\pi}\), one has
\(\rho^A\in C([0,T];\mathcal P_2(\R^d))\) and, for \(0\le s<t\le T\),
\begin{equation}
\label{eq:frozen-energy}
        H(\rho_t^A\mid\pi)
        +\int_s^t \mathcal{I}_{A_r}(\rho_r^A\mid\pi)\dd{r}
        =H(\rho_s^A\mid\pi).
\end{equation}
If \(u_0\coloneqq \mathrm{d}\rho_0/\mathrm{d}\pi\in L^2(\pi)\), then also
\begin{equation}
\label{eq:frozen-l2-energy}
 \chi^2(\rho_t^A\mid\pi)
 +2\int_s^t\!\int(\nabla u_r^A)^\top A_r\nabla u_r^A\dd{\pi}\dd{r}
 =\chi^2(\rho_s^A\mid\pi),
 \qquad 0\le s<t\le T.
\end{equation}
Moreover, \(q_t^A\coloneqq \int|x|^2\dd{\rho_t^A(x)}\) is absolutely continuous and
\begin{gather}
\label{eq:frozen-moment-identity}
 \dot q_t^A=-2\int x^\top A_t\nabla u_t^A\dd{\pi}
 \qquad\text{for almost every \(t\)},\\
\label{eq:frozen-moment-bound}
 \left|\sqrt{q_t^A}-\sqrt{q_s^A}\right|
 \le
 \sqrt{\bar a(t-s)
 (H(\rho_s^A\mid\pi)-H(\rho_t^A\mid\pi))}.
\end{gather}
\end{lemma}
\begin{proof}[Proof of Lemma~\ref{lem:frozen-energy}]
\textit{Strong solution.} Since $A_t$ is uniformly bounded below and above, the coefficients are globally Lipschitz with linear growth, so the SDE has a
unique strong solution with
\(\rho^A\in C([0,T];\mathcal P_2(\R^d))\), and has a uniformly bounded second moment on
\([0,T]\). It\^o's formula then gives
\begin{equation}\label{appeq:qtabscts}
 q_t^A=q_0^A+\int_0^t\left(-2\int x^\top A_r\nabla V(x)\dd{\rho_r^A(x)}
                       +2\Tr A_r\right)\dd{r}.
\end{equation}
In particular, \(q^A\) is absolutely continuous.

Let \(P_{s,t}^A\) be the transition kernel from time $s$ to $t$. Since
\(\nabla\pi+\pi\nabla V=0\), \(\pi\) solves the associated
Fokker--Planck equation and is stationary. In particular, 
\(\pi P_{s,t}^A=\pi\), and the data processing inequality therefore yields
\begin{equation}
\label{eq:frozen-entropy-contraction}
 H(\rho_t^A\mid\pi)\le H(\rho_s^A\mid\pi),
 \qquad 0\le s\le t\le T.
\end{equation}

\textit{Entropy dissipation.} We first show that the absolute continuity of entropy \eqref{eq:frozen-energy} holds for \(0<s<t\le T\). Consider the density
\(p_s^A=\mathrm{d}\rho_s^A/\mathrm{d}x\), which exists for $s \ge 0$ by uniform ellipticity and $\rho_0 \ll \pi$. Note that 
\begin{equation*}
    \int |u_s^A \log u_s^A| \dd{\pi} = \int u_s^A \log u_s^A \dd{\pi} + 2\int (u_s^A \log u_s^A)_- \dd{\pi} \le H(\rho_s^A \mid \pi) + 2e^{-1},
\end{equation*}
from the lower bound $r \log r \ge -e^{-1}$ for $r \ge 0$. We can then bound the entropy of $p_s^A = Z^{-1} e^{-V} u_s^A$ by
\begin{align*}
    \int |p_s^A \log p_s^A| \dd{x} \le H(\rho_s^A \mid \pi) + 2e^{-1} + \int |V| \dd{\rho_s^A} + |\log Z| < \infty
\end{align*}
where we use the quadratic upper bound of $V$ and the uniform second moment bound of $\rho^A$. Since we have uniform ellipticity and the drift has at most linear growth, we apply \cite[Theorem~7.4.1]{BogachevEtAl2015} to conclude 
\(\int_s^t\!\int |\nabla\log u_r^A|^2\dd{\rho_r^A}\dd{r}<\infty\).
Differentiating \(\int u_r^A\log u_r^A\dd{\pi}\) along
\(\partial_ru_r^A=e^V\nabla\cdot(e^{-V}A_r\nabla u_r^A)\) and integrating by
parts gives \eqref{eq:frozen-energy} for \(s>0\).

To include \(s=0\), we first show that entropy is continuous from the right at
the initial time.  Since \(\rho_s^A\to\rho_0\) in \(W_2\), lower
semicontinuity of entropy and \eqref{eq:frozen-entropy-contraction} give
\[
 H(\rho_0\mid\pi)
 \le\liminf_{s\downarrow0}H(\rho_s^A\mid\pi)
 \le\limsup_{s\downarrow0}H(\rho_s^A\mid\pi)
 \le H(\rho_0\mid\pi).
\]
Thus \(H(\rho_s^A\mid\pi)\to H(\rho_0\mid\pi)\). The integral of the relative Fisher information also converges by monotone convergence. Taking the limit \(s\downarrow0\) in \eqref{eq:frozen-energy} gives the same conclusion for $s=0$.

\textit{$\chi^2$ dissipation.} If \(u_0\in L^2(\pi)\), integrating the Fokker--Planck equation gives
\eqref{eq:frozen-l2-energy} for \(s>0\). Continuity in $L^2(\pi)$ gives
\(\chi^2(\rho_s^A\mid\pi)\to\chi^2(\rho_0\mid\pi)\), and letting
\(s\downarrow0\) gives \eqref{eq:frozen-l2-energy} for \(s=0\) similarly.

\textit{Second moment estimates.} Integrating by parts using the uniform second moment bound, for almost every $t$,
\[
 \int x^\top A_t\nabla u_t^A\dd{\pi(x)}
 =-\Tr A_t+\int x^\top A_t\nabla V(x)\dd{\rho_t^A(x)}.
\]
This together with \cref{appeq:qtabscts} shows \eqref{eq:frozen-moment-identity}.  Cauchy--Schwarz applied to the LHS yields
\[
 |\dot q_t^A|
 \le 2\left(\int x^\top A_tx\dd{\rho_t^A}\right)^{1/2}
          \mathcal{I}_{A_t}(\rho_t^A\mid\pi)^{1/2}
 \le 2\sqrt{\bar a q_t^A \mathcal{I}_{A_t}(\rho_t^A\mid\pi)}.
\]
Thus, for every \(\delta>0\),
\[
 \left|\frac {\mathrm{d}}{\mathrm{d}t}\sqrt{q_t^A+\delta}\right|
 \le \sqrt{\bar a \mathcal{I}_{A_t}(\rho_t^A\mid\pi)}
\]
for almost every \(t\).  Integrating over \([s,t]\), applying Cauchy--Schwarz
and \eqref{eq:frozen-energy}, and then letting \(\delta\downarrow0\) proves
\eqref{eq:frozen-moment-bound}.
\end{proof}
\subsection{Local solution and global continuation}
\label{sec:nonlinear-fixed-point}

For a bounded, uniformly positive definite curve of matrix preconditioners \(A = (A_t)\), let \(\rho^A = (\rho^A_t)\) be the distribution under the dynamics \cref{eq:MatrixSDEPath} considered above. Further let $\Phi$ be the operator given by the covariance of these distributions, \(\Phi(A)_t=C(\rho_t^A)\). Solutions of \eqref{eq:intro-sde} then correspond exactly to fixed points of \(\Phi\). To construct a contraction, we need a standard stability estimate on the path space.

\begin{lemma}
\label{lem:frozen-covariance-stability}
Assume that \(\nabla V\) is globally \(L\)-Lipschitz.  Let \(0<\tau<\infty\), \(0<\underline a\le\bar a<\infty\), and let
\(A,B\in C([0,\tau];\mathrm{Sym}_d)\) satisfy
\(\underline a\Id\preceq A_t,B_t\preceq\bar a\Id\) for
\(0\le t\le\tau\).
Couple the solutions of the SDE \cref{eq:MatrixSDEPath} corresponding to the matrix paths \(A\) and \(B\) with the same initial variable and Brownian motion, denoted
\(Y^A,Y^B\). Suppose that
\(\sup_{t\le\tau}\{\E|Y_t^A|^2\vee\E|Y_t^B|^2\}\le M\), and denote
\(\|A-B\|_{\infty,{\rm F}}\coloneqq \sup_{t\le\tau}\|A_t-B_t\|_{\rm F}\). There exists a constant
\(K=K(L,\underline a,\bar a,M,d,|\nabla V(0)|)<\infty\) such that
\begin{equation}
\label{eq:frozen-covariance-stability}
 \sup_{t\le\tau}
 \bigl\|C(\law(Y_t^A))-C(\law(Y_t^B))\bigr\|_{\rm F}
 \le K\sqrt\tau e^{K\tau}\|A-B\|_{\infty,{\rm F}}.
\end{equation}
\end{lemma}

\begin{proof}
Let \(Z_t=Y_t^A-Y_t^B\). It\^o's formula gives
\begin{align}
 \frac{\dd{}}{\dd{t}}\E|Z_t|^2
 &=-2\E\left\langle Z_t,
 A_t\nabla V(Y_t^A)-B_t\nabla V(Y_t^B)\right\rangle +2\|A_t^{1/2}-B_t^{1/2}\|_{\rm F}^2.\label{eq:dEZ2}
\end{align}

The first term of \cref{eq:dEZ2} can be bounded as follows, using the Lipschitz property of \(\nabla V\), the bound
\(A_t\preceq\bar a I\), and Young's inequality:
\begin{align*}
 &-2\E\left\langle Z_t,
 A_t\nabla V(Y_t^A)-B_t\nabla V(Y_t^B)\right\rangle\\
 &\qquad = -2 \E \left\langle Z_t, A_t [\nabla V(Y_t^A)-\nabla V(Y_t^B)]\right\rangle - 2 \E \left\langle Z_t, (A_t - B_t) \nabla V(Y_t^B)\right\rangle\\
 &\qquad\le
 (2\bar a L+1)\E|Z_t|^2
 +\|A_t-B_t\|_{\rm F}^2\,\E|\nabla V(Y_t^B)|^2.
\end{align*}
The second term in this bound can be further bounded by $\E|\nabla V(Y_t^B)|^2 \le 2|\nabla V(0)|^2+2L^2M$. For the second term of \cref{eq:dEZ2}, lower boundedness gives the estimate
\[
 2\|A_t^{1/2}-B_t^{1/2}\|_{\rm F}^2
 \le \frac{1}{2\underline a}\|A_t-B_t\|_{\rm F}^2.
\]
Combining these estimates yields
\[
 \frac{\dd{}}{\dd{t}}\E|Z_t|^2
 \le K\E|Z_t|^2+K\|A_t-B_t\|_{\rm F}^2,
\]
where \(K\) depends only on the parameters stated in the lemma. Gr\"onwall's inequality then gives
\[
 \sup_{t\le\tau}\E|Z_t|^2
 \le K\tau e^{K\tau}\|A-B\|_{\infty,{\rm F}}^2.
\]
Using Jensen and Cauchy--Schwarz, 
\begin{align*}
    \|\mathbb{E} [XX^\top] - \mathbb{E}[YY^\top]\|_F &\le (\mathbb{E} \|X-Y\|^2)^{1/2} (\mathbb{E} (\|X\|+\|Y\|)^2)^{1/2},\\
    \|\mathbb{E}[X]\mathbb{E}[X]^\top -\mathbb{E}[Y]\mathbb{E}[Y]^\top\|_F &\le \|\mathbb{E}[X-Y]\|(\mathbb{E} \|X\| + \mathbb{E}\|Y\|).
\end{align*}
Therefore, any coupling of \((X,Y)\) satisfying \(\E|X|^2\vee\E|Y|^2\le M\) also satisfies
\[
 \|C(\law(X))-C(\law(Y))\|_{\rm F}
 \le4M^{1/2}\bigl(\E|X-Y|^2\bigr)^{1/2}.
\]
Combining this inequality with the above Gr\"onwall bound gives
\eqref{eq:frozen-covariance-stability}.
\end{proof}

The next lemma constructs such a fixed point locally. This is a local version of \cite[Prop. 2 and App. A.3]{Vaes2024}.

\begin{lemma}
\label{lem:local-covariance-fixed-point}
Assume that \(\nabla V\) is globally \(L\)-Lipschitz.  Let
\(\eta\in\mathcal P_2(\R^d)\), \(\eta\ll\pi\), and write
\(h=H(\eta\mid\pi)<\infty\), \(q=\int|x|^2\dd{\eta(x)}\), and
\(c_\eta=e^{-2h}/(2\pi eM_\pi^2)\).
For every \(M>q\), there exists \(\tau>0\) such that
\eqref{eq:intro-sde}, with initial law \(\eta\), has a solution on
\([0,\tau]\), unique among solutions satisfying
\[
 c_\eta\Id\preceq C_t\preceq M\Id,
 \qquad 0\le t\le\tau.
\]
The time \(\tau\) may be chosen uniformly over families for which \(c_\eta\)
and \(M-q\) are bounded away from 0, and
\(q,h,M,L,d\), and \(|\nabla V(0)|\) are bounded from above.
\end{lemma}
\begin{proof}[Proof of Lemma~\ref{lem:local-covariance-fixed-point}]
For \(A\in C([0,\tau];\mathrm{Sym}_d)\), let \(\rho_t^A\) be the law of the
diffusion \cref{eq:MatrixSDEPath} starting from \(\eta\), and define
\(\Phi(A)_t=C(\rho_t^A)\).  Consider the complete metric space of continuous matrix-valued curves
\[
 \mathcal K_\tau
 =\{A\in C([0,\tau];\mathrm{Sym}_d):
       c_\eta\Id\preceq A_t\preceq M\Id\},
 \qquad
 \|A\|_{\infty,{\rm F}}=\sup_{t\le\tau}\|A_t\|_{\rm F}.
\]
Lemma~\ref{lem:entropy-cov-floor} gives
\(c_\eta\Id\preceq C(\eta)\preceq q\Id\prec M\Id\), so this space is
nonempty. It is complete because it is closed in
\(C([0,\tau];\mathrm{Sym}_d)\), which is complete under the sup norm. 

For \(A\in\mathcal K_\tau\), well-posedness and entropy decay from Lemma~\ref{lem:frozen-energy}, as well as the moment bound \eqref{eq:frozen-moment-bound}, gives the following for $t \ge 0$, 
\[
 H(\rho_t^A\mid\pi)\le h,\qquad
 \sqrt{\int|x|^2\dd{\rho_t^A(x)}}
 \le\sqrt q+\sqrt{Mth}.
\]
Now choose any \(\tau>0\) such that
\(\sqrt q+\sqrt{M\tau h}\le\sqrt M\).   Lemma~\ref{lem:entropy-cov-floor} then shows that
\(\Phi\) maps \(\mathcal K_{\tau}\) into itself, where we use the
\(W_2\)-continuity of \(\rho^A_t\) in time to obtain continuity of \(t\mapsto\Phi(A)_t\). 

For matrix curves \(A,B\in\mathcal K_{\tau}\), the stability estimate Lemma~\ref{lem:frozen-covariance-stability} gives
\begin{equation*}
 \|\Phi(A)-\Phi(B)\|_{\infty,{\rm F}}
 \le K\sqrt{\tau}e^{K\tau}
       \|A-B\|_{\infty,{\rm F}},
\end{equation*}
where \(K\) depends only on \(c_\eta,M,L,d\), and \(|\nabla V(0)|\). Decreasing \(\tau\) as necessary makes \(\Phi\) a contraction on $\mathcal{K}_{\tau}$, giving a local unique solution. 
\end{proof}

Using the covariance lower bound of Lemma \ref{lem:entropy-cov-floor}, we can construct continuations of the local solution. This shows global existence and uniqueness for \cref{eq:intro-sde}.

\begin{proof}[Proof of Theorem~\ref{thm:wellposed}]
It remains to prove the global well-posedness and entropy dissipation. The covariance bound \cref{eq:covLowerBound} then follows immediately from \Cref{lem:entropy-cov-floor}, and Lemma \ref{lem:smooth-marginals} gives the upper bound \(M_\pi\le\sqrt{L/(2\pi)}\). 

Let \(q_0=\int|x|^2\dd{\rho_0(x)}\) and choose \(M>q_0\).
Lemma~\ref{lem:local-covariance-fixed-point} gives a local solution on some
\([0,\tau]\), unique among solutions with
\(c_0\Id\preceq C_t\preceq M\Id\). Applying Lemma \ref{lem:frozen-energy} gives the entropy decay \(H(\rho_t\mid\pi)\le H_0\) on this interval, and Lemma \ref{lem:entropy-cov-floor} therefore gives the uniform covariance lower bound \(C_t\succeq c_0\Id\).

We now upper bound the covariance on finite intervals. Consider the second moments
\(q_t=\int|x|^2\dd{\rho_t}\), covariance-weighted relative Fisher information \(I_t=\mathcal{I}_{C_t}(\rho_t\mid\pi)\), and \(u_t=\dd{\rho_t}/\dd{\pi}\). The moment identity
\eqref{eq:frozen-moment-identity} and Cauchy--Schwarz give, for almost every
\(t\),
\begin{align*}
 |\dot q_t|
 =4\left|\int \sqrt{u_t}\,x^\top C_t\nabla\sqrt{u_t}\dd{\pi}\right|\le2\left(\int x^\top C_tx\dd{\rho_t}\right)^{1/2}\sqrt{I_t}.
\end{align*}
Since \(\lambda_{\max}(C_t)\le\Tr C_t\le q_t\), the upper bound is at most \(2q_t\sqrt{I_t}\). Moreover, from the local entropy decay, we have that $q_t \ge d c_0 > 0$, and so $\log q_t$ is differentiable almost everywhere with \(| \mathrm{d}(\log q_t)/\mathrm{d}t| \le 2\sqrt{I_t}\). Integrating this inequality, then applying Cauchy--Schwarz and \cref{eq:frozen-energy},
\begin{align*}
 \log\frac{q_t}{q_s}
 &\le 2\int_s^t\sqrt{I_r}\dd{r}
 \le 2\sqrt{(t-s)\int_s^t I_r\dd{r}}\\
 &=2\sqrt{(t-s)
 (H(\rho_s\mid\pi)-H(\rho_t\mid\pi))}.
\end{align*}
Taking \(s=0\) gives \(q_t\le q_0e^{2\sqrt{tH_0}}\).  Thus, on every finite
interval \([0,T]\),
\[
    c_0\Id\preceq C_t\preceq Q_T\Id,
    \qquad Q_T\coloneqq q_0e^{2\sqrt{TH_0}}.
\]
This a-priori upper bound allows for global continuation. For any $T>0$, a unique solution to \cref{eq:intro-sde} on $[0,T]$ exists, by using the above bound in Lemma \ref{lem:local-covariance-fixed-point} to construct a suitable interval length $\tau$ for a finite cover of the compact interval. Applying the entropy dissipation identity locally and combining the integrals gives 
\begin{equation}
\label{eq:entropy-dissipation-nonlinear}
        H(\rho_t\mid\pi)+\int_s^t \mathcal{I}_{C_r}(\rho_r\mid\pi)\dd{r}
        =H(\rho_s\mid\pi),
        \qquad 0\le s\le t.
\end{equation}
on every compact time interval. In particular, the entropy is non-increasing as desired.
\end{proof}
\section{Sharpness}\label{sec:sharpness}
We now investigate the sharpness of the main bounds given in \Cref{thm:sec1lsi,thm:sec1poincare}, and \Cref{lem:entropy-cov-floor}. Let the target be the one-dimensional standard Gaussian $\pi = N(0, 1)$, and the initial distribution be Gaussian $\rho_0 = N(m_0, v_0)$ with $v_0>0$. This target has (affine invariant) log-Sobolev constant and Poincar\'e constant equal to 1, and corresponding Lipschitz constant $L=1$. The solution of \cref{eq:intro-sde} stays in the space of Gaussians \(\rho_t=N(m_t,v_t)\), satisfying the mean and variance evolutions
\begin{equation}
\label{eq:gaussian-experiment-odes}
        \dot m_t=-v_t m_t, \qquad \dot v_t=2v_t(1-v_t).
\end{equation}
Writing \(a=v_0^{-1}-1\), we get the closed-form solutions
\[
        m_t=m_0\left(\frac{1+a}{e^{2t}+a}\right)^{1/2},\qquad v_t=\frac{1}{1+ae^{-2t}}.
\]
If $m_0 \ne 0$, the relative entropy, and $\chi^2$ divergence for $v_0 \in (0,2)$, are asymptotically 
\[
 H_t\sim\frac{m_0^2}{2v_0}e^{-2t},
 \qquad
 R_t\sim\frac{m_0^2}{v_0}e^{-2t},
\]
giving sharpness of the asymptotic bounds in \Cref{thm:sec1lsi}(ii) and \Cref{prop:poincare}(ii). Now assume that $v_0<1$ and $m_0=0$. \Cref{lem:entropy-cov-floor} gives the lower bound $v_t \ge c_0 I$, where
\begin{equation*}
    H_0 = \frac{1}{2} (v_0 - 1 - \log v_0),\quad c_0 = e^{-2H_0-1} = v_0 e^{-v_0}.
 \end{equation*}
Taking $v_0 \rightarrow 0$, the lower bound of \Cref{lem:entropy-cov-floor} is asymptotically sharp.

Furthermore, for a fixed $\varepsilon \in (0,1)$ and $v_0 \le 1-\varepsilon$, the first time for which $v_t \ge 1-\varepsilon$ is
\begin{equation*}
    T_\varepsilon = \frac{1}{2} \log(\frac{(v_0^{-1}-1)(1-\varepsilon)}{\varepsilon}) = \frac{1}{2} \log v_0^{-1} + \frac{1}{2} \log \frac{1-\varepsilon}{\varepsilon} + o(1).
\end{equation*}
Since $H_0 = \frac{1}{2} \log v_0^{-1} - \frac{1}{2} + o(1)$, this shows the sharpness of the linear $H_0$ factor in \Cref{thm:sec1lsi}(iii), and sharpness up to a factor of $2$ for the coefficient of $\log (\varepsilon^{-1})$.

The exact \(\chi^2\) divergence to $\pi$ when \(v_t<2\) is
\[
        R_t
        =\frac{1}{\sqrt{v_t(2-v_t)}}
          \exp\left(\frac{m_t^2}{2-v_t}\right)-1.
\] 
In the zero mean case, this reduces to $R_0 = 1/\sqrt{v_0(2-v_0)}-1$. The upper bound of \Cref{thm:sec1poincare} is
\begin{equation*}
    T_\varepsilon \le H_0 + \log (16R_0)_+ + \log \varepsilon^{-1},
\end{equation*}
which scales as $\log v_0^{-1} + \log \varepsilon^{-1}$. Comparing with the exact warmup time gives that \Cref{thm:sec1poincare} is asymptotically sharp up to a constant factor of 2. We leave further improvements on the sharpness in terms of constants or logarithmic terms as future work.

\section{Technical details for propagation of chaos}
\subsection{Estimates}
Throughout this section, we assume that \(\pi(\mathrm{d}x)\propto e^{-V(x)}\dd{x}\) has zero mean and identity covariance. Under Assumption \ref{ass:vaes}, we may assume that $V$ itself satisfies \(V\ge1\) and the growth/regularity conditions. 

We use the following Marcinkiewicz--Zygmund estimate:
if \(Z_1,\ldots,Z_J\) are i.i.d.\ centered random variables in
\(\R^d\) and \(p\ge2\), then
\begin{equation}
\label{eq:empirical-average-moment}
 \E\left|\frac1J\sum_{i=1}^J Z_i\right|^p
 \le C_{p,d}J^{-p/2}\E|Z_1|^p.
\end{equation}

The covariance estimates and stopping argument will roughly follow \cite[Introduction and Thm. 3]{Vaes2024}, with small modifications for the additional correction term. The first elementary estimates compare empirical covariances and their square roots, for example \cite[Lem. 2, 3]{Vaes2024}.

\color{black}
\begin{lemma}
\label{lem:coupling-covariance-estimates}
For \(\mu,\nu\in\mathcal P_2(\R^d)\),
\begin{align}
 \|C(\mu)-C(\nu)\|_{\rm F}
 &\le2[W_2(\mu,\delta_0)+W_2(\nu,\delta_0)]W_2(\mu,\nu),
 \label{eq:coupling-covariance-stability}\\
 \|C(\mu)^{1/2}-C(\nu)^{1/2}\|_{\rm F}
 &\le\sqrt2\,W_2(\mu,\nu).
 \label{eq:coupling-square-root-stability}
\end{align}
Let \(Y^1,...,Y^J\) be i.i.d.\ with law \(\rho\).  If \(p\ge2\) and \(\rho\in\mathcal P_{2p}(\R^d)\), then the empirical measure \(\bar\mu^J=J^{-1}\sum_i\delta_{Y^i}\) satisfies
\begin{equation}
\label{eq:iid-covariance-rate}
 \E\|C(\bar\mu^J)-C(\rho)\|_{\rm F}^p\le K_pJ^{-p/2}.
\end{equation}
If in addition \(C(\rho)\succeq\eta\Id\) for some \(\eta>0\), then
\begin{equation}
\label{eq:iid-square-root-rate}
 \E\|C(\bar\mu^J)^{1/2}-C(\rho)^{1/2}\|_{\rm F}^p
 \le K_{p,\eta}J^{-p/2}.
\end{equation}
The constants depend only on their respective parameters, \(d\), and the
\(2p\)-th moment of \(\rho\).
\end{lemma}

\subsection{Finite time: bounded moments and large excursion}\label{appssec:momentsExcursion}
We will further require some bounds on the large excursion probability, for both the finite ensemble and mean field dynamics. These are reminiscent of the uniform bounds given in \cite[Prop. 2, Thm. 3]{Vaes2024}\footnote{In particular, we consider \cite[Thm. 3]{Vaes2024} applied with their $p=8, \ell=0$.}.

\begin{lemma}
\label{lem:ensemble-stopped-coupling}
Consider the corrected finite particle system \eqref{eq:finite-ensemble}, where $\pi$ is normalized to zero mean and identity covariance. Further consider a synchronous coupling, where particles \(\bar X^1_t,\ldots,\bar X^J_t\) evolve according to the mean field dynamics \cref{eq:mf-ensemble}, with the same i.i.d.\ initializations $X_0^{i,J} = \bar X_0^{i} \sim \rho_0$, driven by the same Brownian motions.  Suppose that Assumption \ref{ass:vaes} holds, that
\(\rho_0\in\mathcal P_8(\R^d)\), and that
\(H(\rho_0\mid\pi)<\infty\).  
Then, the ensemble dynamics has a unique global strong solution.

Now set \(q=8\) and \(r=8/3\). For every
\(0<T<\infty\), there exists a constant \(C_T<\infty\) independent of \(J>d+1\), such that the uniform moment bound holds
\begin{equation}
\label{eq:ensemble-uniform-moment}
 \sup_{J>d+1}\frac1J\sum_{i=1}^J
 \E\left[\sup_{t\le T}|X_t^{i,J}|^q+
         \sup_{t\le T}|\bar X_t^i|^q\right]\le C_T.
\end{equation}
Furthermore, there exists $R<\infty$ such that if we define the stopping times
\[
 \theta_R^J\coloneqq 
 \inf\left\{t\ge0:\frac1J\sum_{i=1}^J|X_t^{i,J}|^r\ge R^r\right\}
 \wedge
 \inf\left\{t\ge0:\frac1J\sum_{i=1}^J|\bar X_t^i|^r\ge R^r\right\}.
\]
then for each \(i\), and possibly larger $C_T$,
\begin{align}
 \E\left[\sup_{t\le T}
 |X_{t\wedge\theta_R^J}^{i,J}
       -\bar X_{t\wedge\theta_R^J}^i|^r\right]
 &\le C_TJ^{-r/2},
 \label{eq:ensemble-stopped-coupling}\\
 \mathbb P(\theta_R^J\le T)
 &\le C_T\left(J^{-r/2}+J^{-q/(2r)}\right).
 \label{eq:ensemble-exit-probability}
\end{align}
\end{lemma}

\begin{proof}
\smallskip\noindent\emph{Strong solution by Foster--Lyapunov.}
All coefficients are locally Lipschitz. We first show the global strong solution using a Lyapunov argument. For an ensemble \(x=(x^1,\ldots,x^J)\), denote the empirical measure, empirical mean, and correction terms, by $\mu_x^J$, $m^J$, and $g_i^J$ respectively:
\[
 \mu_x^J=\frac1J\sum_{i=1}^J\delta_{x^i},\qquad
 m^J(x)=\frac1J\sum_{i=1}^Jx^i,\qquad
 g_i^J(x)=\frac{d+1}{J}[x^i-m^J(x)].
\]

Let \(\mathcal L_J\) denote the generator of \cref{eq:finite-ensemble}, and $\mathcal{L}_J^{(0)}$ denote the uncorrected generator applied to $J$ particles. Define the Lyapunov function
\(\Phi_J(x)=J^{-1}\sum_iV(x^i)^4\). From \cite[App. A.1]{Vaes2024}, there exists a constant $C>0$ such that
\(\mathcal L_J^{(0)}\Phi_J\le C\Phi_J\). Further denoting \(V_i=V(x^i)\) and \(\bar V_1=J^{-1}\sum_iV_i\), the contribution from the correction is precisely
\begin{align*}
    (\mathcal L_J-\mathcal L_J^{(0)})\Phi_J= \frac{d+1}{J^2}\sum_j 4V_j^3(x^{j}-m^J)^\top  \nabla V(x^j) .
\end{align*}
From the Lipschitz $\nabla V$ and quadratic lower bound on $V$ in \Cref{ass:vaes}, the $\nabla V(x^j)$ term is bounded by $CV(x^j)^{1/2}$. The drift can be bounded as 
\begin{align*}
    \|x^{j} - m^J\| &\le \|x^{j}\| + J^{-1} \sum_i \|x^i\|\\
    &\le C [V(x^{j})^{1/2} + J^{-1} \sum_i V(x^{i})^{1/2}] \\
    &\le C[V_j^{1/2} + \bar V_1^{1/2}]
\end{align*}
Summing over $j$ yields
\[
 \bigl|(\mathcal L_J-\mathcal L_J^{(0)})\Phi_J\bigr|
 \le \frac{C}{J^2}\sum_{i=1}^J
 \bigl(V_i^4+V_i^{7/2}\bar V_1^{1/2}\bigr)
 \le \frac{C}{J}\Phi_J,
\]
which can be seen using H\"older and Jensen's inequalities, in particular $\bar V_1^4\le\Phi_J(x)$. Hence \(\mathcal L_J\Phi_J\le C\Phi_J\), which implies that a unique global strong solution exists \cite[Thm. 2.1]{meyn1993stability}.

\emph{8th moment bound.} We now address \cref{eq:ensemble-uniform-moment}. Define the stopping times
\(\sigma_n=\inf\{t:\Phi_J(X_t)\ge n\}\), and consider $V_i, \bar V_1$ evaluated at $X_t$. Consider applying It\^o's formula particlewise to \(V(X_{t}^{i,J})^4\), and denote the drift by $ b^i_t$ and martingale part by
\(M_t^{i}\), 
\[  \dd{V_i^4(X_t)} = b^i_t \dd{t} + \dd{M_t^{i}}. \]
Now let $M_t^{i,n} = M^i_{t \wedge \sigma_n}$ be the martingale part of the process stopped at $\sigma_n$. Its quadratic variation is bounded by
\begin{align*}
    \frac{\dd{\langle M^{i,n}\rangle_t}}{\dd{t}}&= 32V_i^6 \nabla V(X^{i,J}_t)^\top C(\mu^J_t)\nabla V(X^{i,J}_t) \mathbf{1}_{\{t \le \sigma_n\}}
 \\ &\le C\mathbf1_{\{t\le\sigma_n\}}V(X_t^{i,J})^7
       \left(\frac1J\sum_jV(X_t^{j,J})\right).
\end{align*}

Now define
\[
 \mathcal Y_t^n\coloneqq \frac1J\sum_i
 \E\!\left[\sup_{s\le t}V(X_{s\wedge\sigma_n}^{i,J})^4\right].
\]
Applying the Burkholder--Davis--Gundy (BDG) inequality followed by Young's inequality gives (compare \cite[Appendix~A.1]{Vaes2024})
\begin{align*}
    \mathbb{E} \sup_{s \le t} |M_s^{i,n}| &\le C_{\mathrm{BDG}} \mathbb{E}\langle M^{i,n}\rangle_t^{1/2}\\
    &\le C \mathbb{E}\left[(\int_0^{t\wedge \sigma_n} V_i^7 \overline V_1 \dd{s})^{1/2}\right]\\
    &\le C \mathbb{E} \left[\left(\sup_{s \le t \wedge \sigma_n} V_i^4\right)^{1/2} \left(\int_0^{t\wedge \sigma_n} V_i^3 \overline V_1 \dd{s}\right)^{1/2}\right]\\
    &\le \frac{1}{2} \mathbb{E}\left[\sup_{s\le t \wedge \sigma_n} V_i^4\right] + C \mathbb{E} \left[\int_0^{t\wedge \sigma_n} V_i^3 \overline V_1 \dd{s}\right]
\end{align*}
Averaging over particles and using \((J^{-1}\sum_iV_i^3)\overline V_1 \le J^{-1}\sum_iV_i^4\) yields
\begin{equation}\label{eq:boundedDiffusion}
 \frac1J\sum_i\E\sup_{s\le t}|M_s^{i,n}|
 \le\frac12\mathcal Y_t^n+C\int_0^{t}\mathcal Y_s^n\dd{s},
\end{equation}
We now bound the drift. Letting $\nabla V_i = \nabla V(X_t^{i,J}), \nabla^2 V_i = \nabla^2V(X_t^{i,J})$, it is given by 
\[
\begin{aligned}
b^i_t
&=4V_i^3\Tr(C_t^J\nabla^2V_i)
+4V_i^2(3-V_i)\nabla V_i^\top C_t^J\nabla V_i\\
&\quad +4V_i^3g_i^J(X_t)^\top\nabla V_i.
\end{aligned}
\]
The growth assumptions in \Cref{ass:vaes} imply
\[
\Tr C_t^J\le C\bar V_1,
\qquad
|\nabla V(X_t^{i,J})|^2\le CV_i,
\qquad
|g_i^J(X_t)|
\le\frac CJ\left(V_i^{1/2}+\bar V_1^{1/2}\right).
\]
Using the bounded Hessian and discarding the negative part of the drift in the second term, yields
\[
(b^i_t)_+
\le
CV_i^3\bar V_1
+\frac CJ\left(V_i^4+V_i^{7/2}\bar V_1^{1/2}\right).
\]
Furthermore, H\"older’s inequality gives
\[
\left(\frac1J\sum_iV_i^3\right)\bar V_1
\le\Phi_J(X_t),
\qquad
\left(\frac1J\sum_iV_i^{7/2}\right)\bar V_1^{1/2}
\le\Phi_J(X_t).
\]
The average positive part of the particlewise drift is then bounded by
\begin{equation}\label{eq:boundedDrift}
\frac1J\sum_i(b^i_t)_+\le C\Phi_J(X_t) + \frac{C}{J}\Phi_J(X_t) \le C \Phi_J(X_t),
\end{equation}
with \(C\) independent of \(J\). Combining the drift and martingale estimates \cref{eq:boundedDiffusion,eq:boundedDrift}, we obtain
\begin{align*}
\mathcal{Y}_t^n
&\le
\mathbb E\Phi_J(X_0)
+\mathbb E\int_0^{t\wedge\sigma_n}
\frac1J\sum_i(b^i_s)_+\dd{s}
+\frac1J\sum_i\mathbb E\sup_{s\le t}|M_s^{i,n}|\\
&\le
\mathbb E\Phi_J(X_0)
+C\int_0^t\mathcal{Y}_s^n\dd{s}
+\frac1J\sum_i\mathbb E\sup_{s\le t}|M_s^{i,n}|\\
&\le
\mathbb E\Phi_J(X_0)
+\frac12 \mathcal{Y}_t^n
+C\int_0^t \mathcal{Y}_s^n\dd{s}.
\end{align*}
Moving $\mathcal{Y}_t^n/2$, noting that $\mathbb{E} \Phi_J(X_0)$ is finite since $\rho_0 \in \mathcal{P}_8$, and applying Grönwall’s inequality, gives a bound uniform in \(n\) and \(J\) on every finite time interval.

Since \(n\mathbb P(\sigma_n\le T)\le\mathcal Y_T^n\), we have that $\sigma_n \rightarrow \infty$ as $n \rightarrow \infty$ almost surely, and Fatou's lemma gives the particle estimate in
\eqref{eq:ensemble-uniform-moment}.  For a mean-field copy, the same estimate follows from It\^o's formula and BDG, with the deterministic path \(C(\rho_t)\), which is bounded on \([0,T]\); alternatively it follows from \cite[Prop. 2]{Vaes2024}. This shows \cref{eq:ensemble-uniform-moment}.

\smallskip\noindent\emph{Stopped coupling.}
Now choose \(R\) sufficiently large so that
\begin{equation}
\label{eq:ensemble-radius-choice}
 (R/2)^r>\E\left[\sup_{t\le T}|\bar X_t^1|^r\right],
\end{equation}
which is possible by \eqref{eq:ensemble-uniform-moment}, and let
\(\theta_R^J\) be the stopping time in the statement.  Write
\[
 \mu_t^J=\frac1J\sum_i\delta_{X_t^{i,J}},\qquad
 \bar\mu_t^J=\frac1J\sum_i\delta_{\bar X_t^i},\qquad
 X_t=(X_t^{1,J},\ldots,X_t^{J,J}).
\]
Let \(e_t^i=X_t^{i,J}-\bar X_t^i\), and define the stopped time $s_R \coloneqq s\wedge\theta_R^J$. To prove \cref{eq:ensemble-stopped-coupling}, we will bound
\[
 F_{r,J}(t) \coloneqq 
 \E\left[\sup_{s\le t}|e_{s_R}^i|^r\right].
\]
By exchangeability, \(F_{r,J}\) does not depend on \(i\). From synchronous coupling, the following diffusion holds with $e_0^i = 0$,
\begin{align*}
 \dd{e_t^i}
 &=-\left[C(\mu_t^J)\nabla V(X_t^{i,J})
       -C(\rho_t)\nabla V(\bar X_t^i)\right]\dd{t}+g_i^J(X_t)\dd{t}\\
 &\quad+\sqrt2\left[C(\mu_t^J)^{1/2}-C(\rho_t)^{1/2}\right]\dd{W_t^i}.
\end{align*}
We first bound the first and third terms, namely the drift without the correction $g_i^J$, as well as the diffusion term. From \Cref{thm:wellposed} and \Cref{lem:smooth-marginals}, the covariance of the mean field equation is uniformly bounded below
\[
 C(\rho_t)\succeq\eta\Id,\qquad
 \eta\coloneqq \frac{e^{-2H(\rho_0\mid\pi)}}{eL},
 \qquad t\ge0.
\]
On \(\{\theta_R^J>0\}\), continuity gives that the stopped empirical \(r\)-moments of the finite-ensemble and mean-field process are at most \(R^r\). On \(\{\theta_R^J=0\}\), we also have $X_{t\wedge\theta_R^J}  = \bar X_{t\wedge\theta_R^J}$ from the synchronous coupling at initialization. 

We also have the simple estimates
\[
 W_2(\mu_{s_R}^J,\bar\mu_{s_R}^J)^2
 \le\frac1J\sum_j|e_{s_R}^j|^2,
\]
and on \(\{\theta_R^J>0\}\),
\[
 \|C(\mu_{s_R}^J)\|_{\rm op}
 +\|C(\bar\mu_{s_R}^J)\|_{\rm op}\le2R^2.
\]
We separate the coefficients into the coupled empirical measures $\mu_t^J,\bar \mu_t^J$, and the sampling error of the mean-field empirical measure $\bar \mu_t^J,\rho_t$. We now claim that the following estimates hold for the drift and diffusion coefficients:
\begin{align}
 \E\bigl|C(\mu_{s_R}^J)\nabla V(X_{s_R}^{i,J})
 -C(\bar\mu_{s_R}^J)
       \nabla V(\bar X_{s_R}^i)\bigr|^r
 &\le C_R\E|e_{s_R}^i|^r,
 \label{eq:stopped-drift-stability}\\
 \E\bigl|[C(\bar\mu_s^J)-C(\rho_s)]\nabla V(\bar X_s^i)\bigr|^r
 &\le C_TJ^{-r/2},
 \label{eq:iid-drift-rate}\\
 \E\|C(\mu_{s_R}^J)^{1/2}
       -C(\bar\mu_{s_R}^J)^{1/2}\|_{\rm F}^r
 &\le C\E|e_{s_R}^i|^r,
 \label{eq:stopped-diffusion-stability}\\
 \E\|C(\bar\mu_s^J)^{1/2}-C(\rho_s)^{1/2}\|_{\rm F}^r
 &\le C_TJ^{-r/2}.
 \label{eq:iid-diffusion-rate}
\end{align}

We show \cref{eq:stopped-drift-stability} using Minkowski's inequality:
\begin{align*}
    &\quad \E\bigl|C(\mu_{s_R}^J)\nabla V(X_{s_R}^{i,J})
 -C(\bar\mu_{s_R}^J)
       \nabla V(\bar X_{s_R}^i)\bigr|^r \\
   &\le C \mathbb{E} |C(\mu^J_{s_R}) (\nabla V(X^{i,J}_{s_R}) - \nabla V(\bar X_{s_R}^i))|^r + C\mathbb{E}|(C(\mu^J_{s_R}) - C(\bar \mu^J_{s_R})) \nabla V(\bar X^{i}_{s_R})|^r \\
   &\le C \esssup\left(\|C(\mu^J_{s_R})\|_{\mathrm{op}}^r  \mathbf{1}_{\{\theta_R^J>0\}}\right) \mathbb{E} \| X^{i,J}_{s_R} - \bar  X^{i}_{s_R}\|^r \\
   &\qquad + C\mathbb{E} \|C(\mu^J_{s_R}) - C(\bar \mu^J_{s_R})\|_{\mathrm{F}}^r\|\nabla V(\bar X^{i}_{s_R})\|^r\\
   &\le C_R \mathbb{E} \|e^i_{s_R}\|^r + C_R \mathbb{E} \left[W_2(\mu^J_{s_R}, \bar \mu^J_{s_R})^r J^{-1} \sum_{j=1}^J\|\nabla V(\bar X^{j}_{s_R})\|^r\right]\\
   &\le C_R \mathbb{E} \|e^i_{s_R}\|^r + C_R \mathbb{E}\left[\left(\frac{1}{J} \sum_j |e^j_{s_R}|^2\right)^{r/2}\left(1 + \frac{1}{J} \sum_j |\bar X^{j}_{s_R}|^r\right)\right]\\
   &\le C_R \mathbb{E} \|e^i_{s_R}\|^r.
\end{align*}
To bound the latter term in the third inequality, it is zero if $\{\theta_R^J = 0\}$, and can be bounded using \cref{eq:coupling-covariance-stability} and $W_2(\mu^J_{s_R}, \delta_0),W_2(\bar \mu^J_{s_R}, \delta_0) \le R$ if $\{\theta_R^J > 0\}$. The average of $\nabla V(\bar X^j_{s_R})$ comes from exchangeability. The fourth inequality comes from the Wasserstein estimate and the Lipschitzness of $\nabla V$, and the final inequality from Jensen and the boundedness of the stopped $r$-th moments.  

To show \cref{eq:iid-drift-rate}, we apply \cref{eq:iid-covariance-rate} and H\"older:
\begin{equation*}
\begin{split}
 &\E\bigl[
 \|C(\bar\mu_s^J)-C(\rho_s)\|_{\rm F}^r
 |\nabla V(\bar X_s^i)|^r\bigr]\\
 &\qquad\le
 \bigl(\E\|C(\bar\mu_s^J)-C(\rho_s)\|_{\rm F}^{3r/2}\bigr)^{2/3}
 \bigl(\E|\nabla V(\bar X_s^i)|^{3r}\bigr)^{1/3}
 \le C_TJ^{-r/2},
\end{split}
\end{equation*}
where the final inequality comes from the uniform 8th moment bound  \cref{eq:ensemble-uniform-moment} for the mean field dynamics. 

The diffusion bound \cref{eq:stopped-diffusion-stability} follows from \cref{eq:coupling-square-root-stability} and Jensen. Since $\rho_s$ has uniformly lower bounded covariance, \cref{eq:iid-diffusion-rate} also follows directly from \cref{eq:iid-square-root-rate}.

We now use BDG to bound $F_{r,J}(t)$. If $\theta_R^J > 0$, then for almost every \(s<\theta_R^J\), H\"older gives
\begin{equation}
\label{eq:ensemble-correction-stopped}
 \frac1J\sum_i|g_i^J(X_s)|^r\le C_{d,R}J^{-r}.
\end{equation}

Applying the BDG inequality to the stopped diffusion for $e^i_t$, the first drift component is bounded by $F_{r,J} + J^{-r/2}$ from \cref{eq:stopped-drift-stability,eq:iid-drift-rate}, and the diffusion component is also bounded by $F_{r,J} + J^{-r/2}$ from \cref{eq:stopped-diffusion-stability,eq:iid-diffusion-rate}. Therefore,
\[
 F_{r,J}(t)
 \le C_{T,R}\int_0^tF_{r,J}(s)\dd{s}+C_{T,R}J^{-r/2}
 +C_T\int_0^t
 \E\!\left[\mathbf1_{\{s\le\theta_R^J\}}|g_i^J(X_s)|^r\right]\dd{s}.
\]
Bounding the final term by \eqref{eq:ensemble-correction-stopped}, Gr\"onwall's lemma proves the stopped bound \eqref{eq:ensemble-stopped-coupling}.

\smallskip\noindent\emph{Exit probability.}
Continuity and the triangle inequality imply the inclusion
\begin{equation*}
\begin{split}
 \{\theta_R^J\le T\}
 \subset{}&
 \left\{\frac1J\sum_i\sup_{t\le T}
 |e_{t\wedge\theta_R^J}^i|^r\ge(R/2)^r\right\}\\
 &{}\cup
 \left\{\frac1J\sum_i\sup_{t\le T}|\bar X_t^i|^r
 \ge(R/2)^r\right\}.
\end{split}
\end{equation*}
Markov's inequality therefore gives
\begin{align*}
 \mathbb P(\theta_R^J\le T)
 &\le \left(\frac2R\right)^r
 \E\left[\frac1J\sum_i\sup_{t\le T}
 |e_{t\wedge\theta_R^J}^i|^r\right] \\
 &\quad+\mathbb P\left(
 \frac1J\sum_i\sup_{t\le T}|\bar X_t^i|^r
 \ge (R/2)^r\right).
\end{align*}
The first term is \(\mathcal{O}(J^{-r/2})\) by
\eqref{eq:ensemble-stopped-coupling}.  For the second term, the summands $\sup_{t\le T}|\bar X_t^i|^r$ are i.i.d.\ under the mean field dynamics. Furthermore, their mean is strictly below \((R/2)^r\) by the choice of $R$ in 
\eqref{eq:ensemble-radius-choice}, and their \(q/r\)-th moments are finite by
\eqref{eq:ensemble-uniform-moment}.  Letting
\(Y_i=\sup_{t\le T}|\bar X_t^i|^r\), and since \(p=q/r=3\), the Marcinkiewicz--Zygmund inequality \eqref{eq:empirical-average-moment} gives
\[
 \E\left|\frac1J\sum_i(Y_i-\E Y_i)\right|^p\le C_TJ^{-p/2} \mathbb{E} \|Y_i - \mathbb{E} Y_i\|^p \le C_T J^{-p/2}.
\]
Set \(\delta_R\coloneqq (R/2)^r-\E Y_1>0\) and
\(\overline {Y_J}=J^{-1}\sum_iY_i\). 
Markov's inequality then bounds the probability of the second event:
\[\mathbb{P}\left(
 \frac1J\sum_i\sup_{t\le T}|\bar X_t^i|^r
 \ge (R/2)^r\right)  \le \mathbb{P} \left(|\overline {Y_J}-\E Y_1|\ge\delta_R\right)\le C_TJ^{-q/(2r)},\]
proving \eqref{eq:ensemble-exit-probability}.
\end{proof}

\subsection{Proof of Proposition~\ref{prop:finitePropChaos}} \label{appssec:finitePropChaos}
Combining the stopped bound as well as the low probability of excursion, we can obtain the desired pathwise propagation of chaos result in finite time. 

\begin{proof}
Decompose the mean-square coupling error according to the stopping time $\theta_R^J$. On the event $\{\theta_R^J > T\}$,
\[
 \E\left[\sup_{t\le T}|X_t^{i,J}-\bar X_t^i|^2 \mathbf{1}_{\{
 \theta_R^J>T\}}\right]
 \le F_{r,J}(T)^{2/r}\le C_TJ^{-1}.
\]
On the exit event $\{\theta_R^J \le T\}$, 
\begin{align*}
    \E\left[\sup_{t\le T}|X_t^{i,J}-\bar X_t^i|^2 \mathbf{1}_
 {\{\theta_R^J\le T\}}\right] &\le \E\left[\sup_{t\le T}|X_t^{i,J}-\bar X_t^i|^{q}\right]^{2/q} \mathbb{P}(\theta_R^J \le T)^{1-2/q}\\
 &\le C_T \left[J^{-r/2} + J^{-q/(2r)}\right]^{1-2/q}\\
 &\le C_T\left[J^{-r(q-2)/(2q)}+J^{-(q-2)/(2r)}\right]\\
 &= C_T[J^{-1} + J^{-9/8}]
\end{align*}

The second inequality comes from the uniform bound \eqref{eq:ensemble-uniform-moment} to bound the $q$th moment, and \eqref{eq:ensemble-exit-probability}. Combining the two bounds yields the desired pathwise bound \cref{eq:ensemble-poc-rate}. The averaged Wasserstein marginal bound \cref{eq:ensemble-poc-marginal-rate} follows immediately from averaging the coupling of the first $k$ coordinates. 
\end{proof}

\subsection{Proof of Corollary \ref{cor:triangleIneq}}\label{appsec:proofTriangle}

\begin{proof}
Triangle inequality gives 
\[W_2^{(k)} (\bar \rho_T^{J,(k)}, \bar \pi^{\otimes k}) \le W_2^{(k)} (\bar \rho_T^{J,(k)}, \bar \rho_T^{\otimes k}) + W_2^{(k)} (\bar\rho_T^{\otimes k}, \bar\pi^{\otimes k}).\]
The first term is bounded by $\sqrt{K_T^{\rm aff}/J}$ by \cref{eq:ensemble-poc-marginal-rate}. The second term can be bounded by the appropriate functional inequalities. The LSI for $\bar \pi$ implies the Talagrand inequality
\[
 W_{2}^2(\bar \rho_T,\bar \pi)
 \le\frac{2}{\laffls}H(\bar \rho_T\mid \bar\pi).
\]
For the Poincar\'e estimate, \cite[Thm. 1.1.2]{liu2020poincare} gives the estimate
\begin{equation*}
    W_2^2(\bar \rho_T, \bar \pi) \le \frac{2}{\laffp} \chi^2(\bar\rho_T \mid \bar\pi).
\end{equation*}
Combining the respective estimates with the a-priori decay rates in \Cref{thm:sec1lsi}(i), \Cref{prop:poincare}(i) and changing coordinates gives the finite ensemble bounds \cref{eq:propchaosLSI,eq:propchaosPoincare}.
\end{proof}

\subsection{Gaussian: Covariance error} \label{appsec:gaussianCovErr}
We first prove the first part of \Cref{prop:gaussianPropChaos}, the covariance error bounds \cref{eq:gaussian-inverse-covariance-error,eq:gaussian-covariance-error}. The key will be splitting the empirical mean and covariance into being driven by two independent Brownian motions, along with a finite 8th moment of an inverse Wishart matrix. We denote the inverse empirical covariance and inverse mean-field covariances as $R_t \coloneqq S_t^{-1}$ and $Q_t \coloneqq C_t^{-1}$ respectively.

\begin{proof}
\emph{Mean-field equations.} Under the mean-field equation \cref{eq:intro-sde}, directly applying It\^o's formula gives the following closed form updates for the mean and covariance
\begin{equation}
\label{eq:gaussian-meanfield-matrix}
 \dot m_t=-C_tm_t,
 \qquad
 \dot C_t=2C_t-2C_t^2,
 \qquad
 Q_t=\Id+e^{-2t}(C_0^{-1}-\Id).
\end{equation}
The last equation follows from solving the ODE on $C_t$. In particular, \(C_t\) and \(Q_t\) are uniformly bounded on
\([0,\infty)\), between $C_0$ or $C_0^{-1}$ respectively and the identity matrix.

For the corrected particle system \cref{eq:finite-ensemble}, let \(X_t = (X_t^{1,J}\ ... \ X_t^{J,J}) \in \R^{d \times J}\) be the matrix of particles, and \(W_t\) be the matrix of Brownian motions.
Let \(P=\Id_J-J^{-1}\boldsymbol 1_J\boldsymbol 1_J^\top\) be the projection onto $\langle \mathbf{1}_J\rangle^\perp$, and define the centered ensemble matrix
\(E_t \coloneqq X_tP\), with columns \(X_t^{i,J}-m_t^J\). The empirical covariance can then be written as \(S_t=J^{-1}E_tE_t^\top\). 

Projecting \cref{eq:finite-ensemble}, the centered ensemble \(E_t\) satisfies
\begin{equation}\label{eq:Et}
 \dd{E_t}=\left[-S_t+\frac{d+1}{J}\Id\right]E_t\dd{t}
       +\sqrt{2S_t}\dd{W_t}P.
\end{equation}
We now split $W_t$ into the average and centered components. On the interval where \(S_t\succ0\), define the Brownian motions
\begin{equation}\label{eq:BrownianRedefined}
 \dd{B_t^0}=J^{-1/2}\sum_{i=1}^J\dd{W_t^i},\qquad
 \dd{B_t}=J^{-1/2}\dd{W_t}PE_t^\top S_t^{-1/2}.
\end{equation}
The matrix \(U_t\coloneqq J^{-1/2}PE_t^\top S_t^{-1/2}\) satisfies
\(U_t^\top U_t=\Id\) and \(\boldsymbol 1_J^\top U_t=0\).
L\'evy's characterization therefore gives that \(B^0\) and \(B\) form a joint Brownian motion on this interval, in particular, they are independent. The empirical mean and empirical covariance are driven by these independent Brownian motions,
\begin{align}
 \dd{m_t^J}&=-S_tm_t^J\dd{t}+\sqrt{\frac{2S_t}{J}}\dd{B_t^0},
 \label{eq:gaussian-particle-mean-matrix}\\
 \dd{S_t}&=\left(2(1+d/J)S_t-2S_t^2\right)\dd{t}\notag\\
 &\quad+\sqrt{\frac2J}\left[
 S_t^{1/2}\dd{B_t}S_t^{1/2}+S_t^{1/2}\dd{B_t^\top} S_t^{1/2}\right].
 \label{eq:gaussian-particle-covariance-matrix}
\end{align}

If \(J>d+1\), the initial ensemble has \(S_0\succ0\) almost surely.
Furthermore, \Cref{lem:ensemble-stopped-coupling} gives that the particle system is nonexplosive and has a global strong solution. Define the degeneration stopping time
\(\tau_\partial=\inf\{t\ge0:\lambda_{\min}(S_t)=0\}\).
For \(t<\tau_\partial\), It\^o gives %\footnote{The derivatives are $D \log\det(S)[H] = \Tr(S^{-1}H),\, D^2 \log\det(S)[H,H] = -\Tr(S^{-1}HS^{-1}H)$.}
\begin{equation}
\label{eq:gaussian-logdet}
 \dd{\log\det S_t}
 =\left[2d\left(1-\frac1J\right)-2\Tr S_t\right]\dd{t}
   +2\sqrt{\frac2J}\Tr(\dd{B_t}),
\end{equation}
which is also non-explosive. Therefore, $\tau_\partial = \infty$ almost surely, and the empirical covariance is positive for all time almost surely.

\smallskip\noindent\emph{Inverse covariance estimate.}
Applying It\^o's formula to \(R_t=S_t^{-1}\) yields
\begin{align}
 \dd{R_t} &= -S_t^{-1}(2(1+{d}/{J})S_t - 2S_t^2) S_t^{-1} \dd{t} + \frac{2}{J} S_t^{-1/2} (\dd{B_t} + \dd{B_t^\top})^2S_t^{-1/2} \notag \\ &\qquad - \sqrt{\frac{2}{J}} S_t^{-1/2} (\dd{B_t} + \dd{B_t^\top}) S_t^{-1/2} \notag \\
 &=\left[\left(-2+\frac{2d+4}{J}\right)R_t+2\Id\right]\dd{t}
 -\sqrt{\frac2J}R_t^{1/2}(\dd{B_t}+\dd{B_t^\top})R_t^{1/2}.\label{eq:gaussian-inverse-matrix-sde}
\end{align}
Let \(b_d\coloneqq 2d+4\) and
\(\Delta_t \coloneqq R_t-Q_t\).  By the closed form of $Q_t$ in \eqref{eq:gaussian-meanfield-matrix},
\begin{equation}
\label{eq:gaussian-inverse-difference}
 \dd{\Delta_t}=\left(-2+\frac{b_d}J\right)\Delta_t\dd{t}
 +\frac{b_d}JQ_t\dd{t}
 -\sqrt{\frac2J}R_t^{1/2}(\dd{B_t}+\dd{B_t^\top})R_t^{1/2}.
\end{equation}
If \(G_{ab}(R)\) are the matrix diffusion coefficients in this equation, then
\begin{equation}
\label{eq:gaussian-noise-contraction}
 \sum_{a,b}\|G_{ab}(R)\|_{\mathrm F}^2
 =\frac4J\{(\Tr R)^2+\Tr(R^2)\}
 \le\frac{4(d+1)}J\|R\|_{\mathrm F}^2.
\end{equation}

Now consider \(u_t=\|\Delta_t\|_{\mathrm F}^2\). We will bound its drift and initialization, which will give the desired bound by Gr\"onwall. Define the stopping times
\[
 \tau_n\coloneqq \inf\{t\ge0:\Tr R_t+\Tr S_t\ge n\}.
\]
Defining \(a_J\coloneqq -2+b_d/J\), It\^o's formula and \eqref{eq:gaussian-noise-contraction} give up to stopping time \(\tau_n\), 
\begin{align*}
 \dd{u}&=2a_Ju\dd{t}+\frac{2b_d}{J}\langle\Delta,Q\rangle_{\mathrm F}\dd{t}
 +\frac{4}{J}[(\Tr R)^2+\Tr(R^2)]\dd{t}+\dd{M^u_t},\\
 \frac{\dd{\langle M^u\rangle_t}}{\dd{t}}
 &\le 4u\sum_{a,b}\|G_{ab}(R)\|_{\mathrm F}^2
 =\frac{16}{J}u[(\Tr R)^2+\Tr(R^2)].
\end{align*}
Cauchy--Schwarz gives a bound on the quadratic variation of the martingale:
\[
 (\Tr R)^2+\Tr(R^2)
 \le(d+1)\|R\|_{\mathrm F}^2
 \le2(d+1)(u+\|Q\|_{\mathrm F}^2).
\]
Applying It\^o's formula to \(u^2\),
\begin{equation*}
    \dd{u^2} = b_t \dd{t} + 2 u \dd{M_t^u},
\end{equation*}
where the drift $b_t$ can be controlled using the preceding bounds and the uniform boundedness of \(Q_t\), 
\begin{align*}
    b_t &=  4a_J u^2 + \frac{4b_d}{J} \langle \Delta_t, Q_t\rangle_F u + \frac{8}{J}[(\Tr R)^2+\Tr(R^2)] u + \frac{\dd{\langle M^u\rangle_t}}{\dd{t}} \\
    &\le \left(-8+\frac{4b_d+48(d+1)}J\right)u^2
 +\frac CJ u^{3/2}+\frac CJ u.
\end{align*}

For sufficiently large \(J\), Young's inequality absorbs the last two terms into the negative quadratic term. Therefore, the drift of $u_t^2$ is upper bounded by
\(b_t \le -\kappa_{\rm inv}u_t^2+C/J^2\) for some \(\kappa_{\rm inv}>0\) independent
of \(t\) and \(J\), and some constant $C$ depending only on the quantities in the proposition's statement.

\begin{remark}
    Feasible $J$ are given when the coefficient of $u^2$ is strictly negative, which is equivalent to $J > 7d+8$.
\end{remark}

We now bound the 4th moment of $\Delta$ at initialization. Since the particles are i.i.d., the initial covariances satisfy
\[
 \mathsf A_0\coloneqq C_0^{-1/2}S_0C_0^{-1/2}=J^{-1}W,
 \qquad W\sim\operatorname{Wishart}_d(\Id,J-1).
\]
H\"older's inequality gives
\begin{equation}\label{eq:A0Inverse}
 \E\|\mathsf A_0^{-1}-\Id\|_{\rm F}^4
 \le
 \bigl(\E\|\mathsf A_0^{-1}\|_{\rm op}^8\bigr)^{1/2}
 \bigl(\E\|\mathsf A_0-\Id\|_{\rm F}^8\bigr)^{1/2}.
\end{equation}

We first uniformly bound the 8th moment of $\mathsf A_0^{-1}$ as follows. Write $W$ as
\begin{equation*}
    W = \begin{pmatrix}
        \mathbf{g}^\top\mathbf{g} & \mathbf{g}^\top \mathbf{G}\\
        \mathbf{G}^\top \mathbf{g} & \mathbf{G}^\top\mathbf{G}
    \end{pmatrix},
\end{equation*}
where $\mathbf{g}$ is a $J-1$ dimensional standard Gaussian and $\mathbf{G} \in \R^{(J-1) \times (d-1)}$ has independent standard Gaussian entries. Using Schur complements, the top left entry satisfies
\begin{align*}
    (W^{-1})_{11}^{-1} &= \mathbf{g}^\top \mathbf{g} - \mathbf{g}^\top \mathbf{G}(\mathbf{G}^\top \mathbf{G})^{-1} \mathbf{G}^\top \mathbf{g}.
\end{align*}
The matrix $\mathbf{G}(\mathbf{G}^\top \mathbf{G})^{-1} \mathbf{G}^\top$ is almost surely a projection onto a $d-1$ dimensional subspace of $\R^{J-1}$, and is also independent of $\mathbf{g}$. Therefore, the top left element satisfies $(W^{-1})_{11}^{-1} \sim \chi_{J-d}^2$. Repeating this argument for the other diagonal entries, we get that all diagonal elements of $W^{-1}$ are inverse chi-squared distributed with $J-d$ degrees of freedom. For \(J-d>16\), the 8th moment of the inverse chi-squared distribution is finite. In particular, the following upper bound holds independent of $J>d+16$,
\[
 \E\|\mathsf A_0^{-1}\|_{\rm op}^8
 \le J^8d^7\sum_{i=1}^d\E (W^{-1})_{ii}^8
 =\frac{J^8d^8}{\prod_{r=1}^8(J-d-2r)}\le C_d.
\]
\begin{remark}
    This is the last restriction on $J>J_*$ and we can take $J_* = \max(7d+8, d+16)$. 
\end{remark}

To bound the second factor of \cref{eq:A0Inverse}, represent
\(W=\sum_{k=1}^{J-1}Z_kZ_k^\top\) with independent $d$ dimensional \(Z_k\sim N(0,\Id)\).  Then
\[
 \mathsf A_0-\Id
 =\frac1J\sum_{k=1}^{J-1}(Z_kZ_k^\top-\Id)-\frac1J\Id.
\]
Applying Marcinkiewicz--Zygmund \eqref{eq:empirical-average-moment} with \(p=8\) to the
sum and adding back the
\(-J^{-1}\Id\) term gives
\(\E\|\mathsf A_0-\Id\|_{\rm F}^8\le CJ^{-4}\).
Combining with the uniform bound on $\E\|\mathsf A_0^{-1}\|_{\rm op}^8$ and conjugating \cref{eq:A0Inverse} by \(C_0^{-1/2}\) gives the desired covariance error bound at initialization
\[\E u_0^2=\E\|R_0-Q_0\|_{\rm F}^4\le C/J^2.\]

Applying the drift inequality $b_t \le -\kappa_{\rm inv}u_t^2+C/J^2$ to
\(e^{\kappa_{\rm inv}(t\wedge\tau_n)}u_{t\wedge\tau_n}^2\) and taking
expectations yields
\[
 \E\!\left[e^{\kappa_{\rm inv}(t\wedge\tau_n)}
 u_{t\wedge\tau_n}^2\right]
 \le \E u_0^2+\frac{C}{\kappa_{\rm inv}J^2}
 (e^{\kappa_{\rm inv}t}-1).
\]
Since \(\tau_n\uparrow\infty\) almost surely by nonexplosion and the non-degeneration argument above, Fatou's lemma and the initial estimate gives \eqref{eq:gaussian-inverse-covariance-error}:
\[
 \E u_t^2
 \le e^{-\kappa_{\rm inv}t}\E u_0^2
    +\frac{C}{\kappa_{\rm inv}J^2}
       (1-e^{-\kappa_{\rm inv}t})
 \le\frac C{J^2}.
\]

\smallskip\noindent\emph{Covariance estimate.}
Let \(\zeta_t=\Tr S_t\), then
\[
 \dd{\zeta_t}
 =(-2\Tr(S_t^2)+2(1+d/J)\zeta_t)\dd{t}+\dd{M_t},
 \qquad
 \frac{\dd{\langle M\rangle_t}}{\dd{t }}=\frac8J\Tr(S_t^2).
\]
For each fixed integer \(p\ge1\), It\^o's formula gives that the drift of \(\zeta^p_t\) is
\begin{equation*}
    -2p \zeta_t^{p-1} \Tr(S_t^2) + 2p(1+d/J) \zeta_t^p + \frac{4p(p-1)}{J} \zeta^{p-2}_t \Tr(S_t^2).
\end{equation*}
Using \(d^{-1}(\Tr S)^2\le\Tr(S^2)\le(\Tr S)^2\), the drift is then bounded by 
\[
 -c_p\zeta_t^{p+1}+C_p\zeta_t^p
 \le-\bar c_p\zeta_t^p+\bar C_p.
\]
Here the constants can be chosen independent of \(J\). Localizing on $\tau_n$ as before and applying Gr\"onwall gives
\begin{equation}\label{eq:momentsTrS}
 \sup_{t\ge0}\E\zeta_t^p\le
 C_p[1+\E\zeta_0^p],
\end{equation}
for some possibly different constant $C_p$ depending on $p,d$. 

We can bound $\mathbb{E} \zeta_0^p$ for $1 \le p \le 8$. Observe that since $S_0 = C_0^{1/2} \mathsf A_0 C_0^{1/2}$,
\[
 \E\|S_0\|_{\rm F}^p
 \le\|C_0\|_{\rm op}^p\E\|\mathsf A_0\|_{\rm F}^p\le C_p,
\]
for some constant $C_p$ independent of $J$, where the last bound follows from
\(\E\|\mathsf A_0-\Id\|_{\rm F}^8\le CJ^{-4}\). Taking \(p=4\) and using the equivalence of matrix norms gives
\[
 \sup_{t\ge0,\,J> J_*(d)}\E\|S_t\|_{\rm F}^4<\infty.
\]
Finally, using $S_t-C_t=-S_t\Delta_tC_t$ and the boundedness of \(C_t\), Cauchy--Schwarz gives
\[
 \E\|S_t-C_t\|_{\mathrm F}^2
 \le C\bigl(\E\|S_t\|_{\mathrm F}^4\bigr)^{1/2}
       \bigl(\E\|\Delta_t\|_{\mathrm F}^4\bigr)^{1/2}
 \le\frac KJ,
\]
showing \eqref{eq:gaussian-covariance-error}. 
\end{proof}

\subsection{Gaussian: Coupling error} \label{appsec:gaussianPathErr}
Now that the difference in covariances and their inverses are bounded uniformly in time, we obtain the control needed for the second part of \Cref{prop:gaussianPropChaos}, which is the uniform-in-time mean-square coupling error. 

\begin{proof}[Proof of \cref{eq:gaussian-uniform-chaos-standard}]
Let \(e^i_t=X_t^{i,J}-\bar X_t^i\), the centered ensemble
\(z^i_t=X_t^{i,J}-m_t^J\), and the mean field ensemble
\(\bar X_t=(\bar X_t^1\ \ldots\ \bar X_t^J)\). Further define
\[
 \mathcal E_t=\frac1J\sum_i|e^i_t|^2,
 \qquad D_t=\E\mathcal E_t,
 \qquad \overline M_t=\frac1J\sum_i|\bar X_t^i|^2.
\]
We wish to uniformly bound $D_t$ for all time. The particlewise difference between the two dynamics $e_i$ satisfies
\[
 \dd{e^i_t}=-S_te^i_t \dd{t}-(S_t-C_t)\bar X_t^i\dd{t}
 +\frac{d+1}{J}z^i_t\dd{t}
 +\sqrt{2}(S_t^{1/2}-C_t^{1/2})\dd {W_t^i}.
\]
\textit{Uniform moment bound.} 
To justify taking expectations in the evolution of $\mathcal{E}_t$, we first prove the uniform moment estimate
\begin{equation}
\label{eq:gaussian-ensemble-moments}
 \sup_{t\ge0,\,J> J_*(d)}
 \E\left[|m_t^J|^2+\Tr S_t+\overline M_t\right]^8<\infty.
\end{equation}
The bound \cref{eq:momentsTrS} controls the 8th moment for \(\Tr S_t\), while the Gaussian mean-field solution \cref{eq:gaussian-meanfield-matrix} controls the moments for \(\overline M_t\). It remains only to control the 16th moment of the empirical mean \(m_t^J\). 

Recall that $m_t^J$ satisfies \cref{eq:gaussian-particle-mean-matrix}, an OU process when conditioned on $\mathcal{S} \coloneqq (S_t)_{t \ge 0}$. Moreover, $(m_0^J, B^0)$ is independent of $\mathcal{S}$. The solution can be written in terms of a two-parameter family of random matrices \(\Phi(t,s)\) solving
\[
 \partial_t\Phi(t,s)=-S_t\Phi(t,s),\qquad \Phi(s,s)=\Id,
 \qquad \Phi_t\coloneqq \Phi(t,0),\quad 0\le s \le t.
\]
Using the identity $\Phi(t,s) = \Phi_t \Phi_s^{-1}$, we obtain that
\[\partial_s \Phi(t,s) = \Phi_t \Phi_s^{-1} S_s = \Phi(t,s) S_s.\]
Conditioned on $\mathcal{S}$, \(m_t^J\) is Gaussian and has the representation
\[
 m_t^J=\Phi_tm_0^J+\sqrt{\frac2J}
       \int_0^t\Phi(t,s)S_s^{1/2}\dd{B_s^0}.
\]
where we recall that $B_t^0$ is the averaged $d$-dimensional Brownian motion in \cref{eq:BrownianRedefined}. Its conditional mean is \(\mathbb{E}_{\mathcal{S}}[m_t^J] = \Phi_tm_0\), and its covariance is
\begin{align*}
 \Cov_{\mathcal{S}}(m_t^J) &= \frac{1}{J}\left[\Phi_t C_0 \Phi_t^\top
 +2\int_0^t\Phi(t,s)S_s\Phi(t,s)^\top \dd{s}\right]\\
 &=\frac{1}{J}\left[\Id+\Phi_t(C_0-\Id)\Phi_t^\top\right],
\end{align*}
using $\partial_s (\Phi(t,s)\Phi(t,s)^\top) = 2\Phi(t,s) S_s\Phi(t,s)^\top$. Since \(S_t\succeq0\), \(\|\Phi(t,s)\|_{\rm op}\le1\). The $m_t^J$ are therefore conditionally Gaussian with uniformly bounded mean and covariance over all time. Hence, the 16th moment of $m_t^J$ is uniformly bounded, and \eqref{eq:gaussian-ensemble-moments} follows.

\textit{Coupling estimate.} The moment estimate \cref{eq:gaussian-ensemble-moments} provides enough regularity to take expectations when It\^o's formula is applied to $\mathcal{E}_t$. For almost every $t$,
\begin{align}
 D_t'&=-2J^{-1}\sum_{i=1}^J\E [(e^i_t)^\top S_te^i_t]
 -2J^{-1}\sum_{i=1}^J\E [(e^i_t)^\top (S_t-C_t)\bar X^i_t]\notag\\ 
 &\quad +\frac{2(d+1)}{J^2}\sum_{i=1}^J\E [(e^i_t)^\top z^i_t]
 +2\E\|S_t^{1/2}-C_t^{1/2}\|_{\mathrm F}^2.
 \label{eq:gaussian-tagged-energy}
\end{align}

Set $c_\star=\min\{1,\lambda_{\min}(C_0)\}$, and define the event 
\(G_t=\{\lambda_{\min}(S_t)\ge c_\star/2\}\).  On \(G_t^c\),
\(\lambda_{\max}(R_t)>2c_\star^{-1}\), whereas the closed form solution \cref{eq:gaussian-meanfield-matrix} gives
\(\lambda_{\max}(Q_t)\le c_\star^{-1}\).  Hence
\[
 \|R_t-Q_t\|_{\rm F}\ge\|R_t-Q_t\|_{\rm op}
 \ge\lambda_{\max}(R_t)-\lambda_{\max}(Q_t)>c_\star^{-1}.
\]
From Markov's inequality and the uniform-in-time inverse covariance error bound \eqref{eq:gaussian-inverse-covariance-error}, $G_t^c$ happens with probability bounded by 
\[
 \sup_{t\ge0}\mathbb P(G_t^c)\le \sup_{t \ge 0} \mathbb{P} (\|R_t - Q_t\|_{\mathrm{F}} > c_\star^{-1}) \le \frac K{J^2},
\]
where $K$ is some constant depending only on $d, \|C_0\|_{\mathrm{op}}, \|C_0^{-1}\|_{\mathrm{op}}$.

It remains to estimate the terms in \eqref{eq:gaussian-tagged-energy}. Since \(S_t\succeq c_\star\Id/2\) on \(G_t\) and \(S_t\succeq0\) everywhere, the first term is bounded by
\begin{align*}
 -2J^{-1} \sum_{i=1}^J \E [(e^i_t)^\top S_te^i_t]
 \le-c_\star \mathbb{E}[ \mathcal{E}_t \mathbf{1}_{G_t}] = -c_\star D_t + c_\star \mathbb{E} [\mathcal{E}_t \mathbf{1}_{G_t^c}].
\end{align*}
The last expectation is uniformly bounded by \cref{eq:gaussian-ensemble-moments}: by triangle inequality, $\mathcal E_t\le 2J^{-1} \sum_i [|X_t^{i,J}|^2 + |\bar X_t^i|^2]=
2\{|m_t^J|^2+\Tr S_t+\overline M_t\}$, therefore
\begin{align*}
 \sup_{t\ge0}\E(\mathcal E_t\mathbf1_{G_t^c})\le
 \left(\sup_{t\ge0}\E\mathcal E_t^2\right)^{1/2}
 \left(\sup_{t\ge0}\mathbb P(G_t^c)\right)^{1/2}
 \le\frac CJ.
\end{align*}
The absolute value of the second term of \cref{eq:gaussian-tagged-energy} can be bounded using Young's inequality, with the estimate \cref{eq:gaussian-inverse-covariance-error,eq:gaussian-ensemble-moments}
\begin{align*}
 &\quad 2\E|J^{-1} \sum_i (e^i_t)^\top (S_t-C_t)\bar X^i_t| \\
 &\le\frac{c_\star}{4} D_t+\frac{4}{c_\star}
 \E\left[\|S_t-C_t\|_{\rm op}^2\overline M_t\right]\\
 &\le \frac{c_\star}{4} D_t + \frac{4}{c_\star} \sup_{t \ge 0} \|C_t\|_{\rm op}^2\bigl(\E\|R_t - Q_t\|_{\mathrm F}^4\bigr)^{1/2}
       \left(\E\left[\|S_t\|_{\mathrm F}^4\overline M_t^2\right]\right)^{1/2}\\
       &\le \frac{c_\star}{4} D_t + \frac{C}{J}.
\end{align*}

The third term uses Cauchy--Schwarz, Young's inequality,
\(J^{-1} \sum_i \|z^i_t\|^2=\Tr S_t\), and the uniform first moment in
\eqref{eq:gaussian-ensemble-moments}:
\begin{equation*}
    \frac{2(d+1)}J\E|J^{-1} \sum_i (e^i_t)^\top z^i_t|
 \le \frac{c_\star}{4} D_t+\frac{C}{J^2}. 
\end{equation*}

To bound the final term of \cref{eq:gaussian-tagged-energy}, we use the matrix estimate as used in \cite[App. B.2.]{Vaes2024}: for
\(A\succeq0\) and \(B\succeq c_\star\Id\),
\[
 \|A^{1/2}-B^{1/2}\|_{\mathrm F}
 \le c_\star^{-1/2}\|A-B\|_{\mathrm F}.
\]
Applying this with \(A=S_t\) and \(B=C_t \succeq c_\star I\), then using the covariance error bound \eqref{eq:gaussian-covariance-error}, the final term of \cref{eq:gaussian-tagged-energy}
is bounded by \(C/J\). Summing all the upper bounds yields the inequality
\[
 D_t'\le-\frac{c_\star}{2}D_t+\frac CJ.
\]
Here and above, $C$ is a constant depending on $d, |m_0|,\|C_0\|_{\rm op}, \|C_0^{-1}\|_{\rm op}$. Since \(D_0=0\), Gr\"onwall's inequality proves the coupling bound \eqref{eq:gaussian-uniform-chaos-standard}. The final statement on subsets of particles follows from exchangeability: for each $i$, $\mathbb{E}|e^i_t|^2 = D_t = \mathcal{O}(J^{-1})$.
\end{proof}

\section{Experiment: Bimodal Distribution}\label{sec:experiments}
\begin{figure}[t]
\centering
\includegraphics[width=0.92\textwidth]{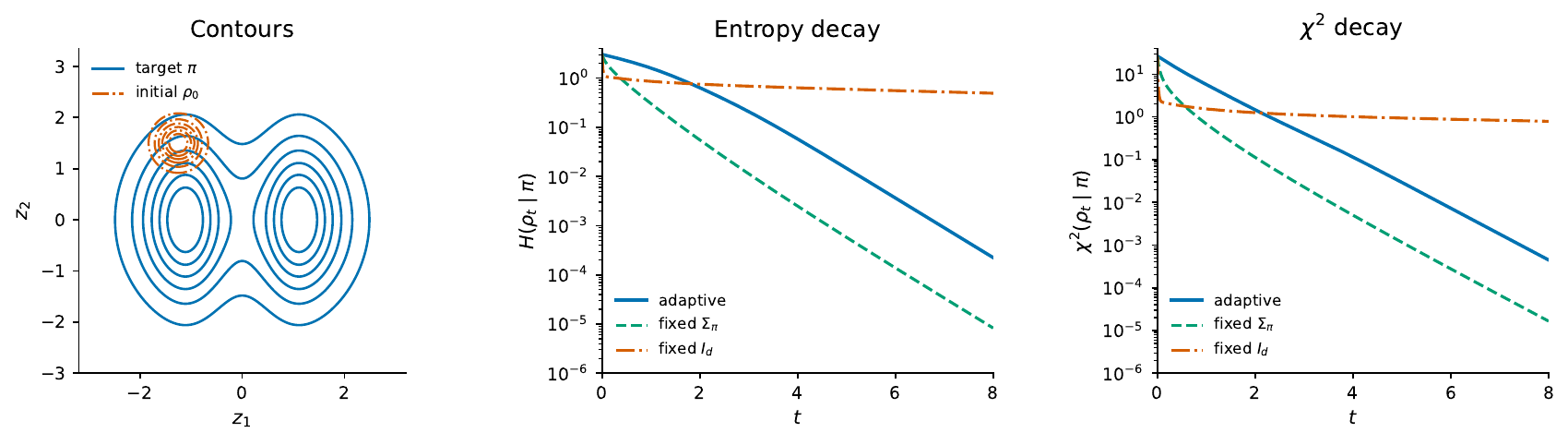}
\caption{Bimodal target $\pi'$ and initial distribution $\rho_0'$ before scaling, as well as the convergence behavior under different types of Langevin preconditioning in terms of entropy and $\chi^2$. We observe that convergence is slow without preconditioning, and the adaptive preconditioning rapidly approaches the same rate as preconditioning with the target's covariance. }
\label{fig:non-gaussian-warmup}
\end{figure}

We now provide an experiment demonstrating the convergence behavior in the mean-field and finite-particle regimes. In 2 dimensions \(z=(z_1,z_2)\), fix
\(s=0.6\), and define a bimodal target and Gaussian initial distribution, visualized in \Cref{fig:non-gaussian-warmup},
\[
 \pi'(z)\propto
 \exp\left(-\frac{z_1^2+z_2^2}{2}
             -2e^{-z_1^2/(2s^2)}\right),
 \qquad
 \rho_{0}'= N((-1.25,1.5),0.08\Id).
\]

To demonstrate the effectiveness of affine invariance, we apply a coordinate-wise scaling so that the marginal variances are $10^{3/2}$ and $10^{-3/2}$, followed by a rotation by $\pi/6$. This gives a scaled target $\pi$ and initialization $\rho_0$, where \(\det\Sigma_\pi=1\) and \(\operatorname{cond}(\Sigma_\pi)=10^3\). We first compare the mean-field dynamics \cref{eq:intro-sde} with a standard Langevin diffusion, and a Langevin diffusion preconditioned by $\Sigma_\pi$. The flow and divergences are computed through numerical integration. For the mean field dynamics, we work in the original pre-transformation coordinates. In the first marginal, we numerically integrate over $[-7,7]$ with mesh size $10^{-2}$. The second marginal of the target and initialization are Gaussian, which have easily computable Wasserstein distances, entropy and $\chi^2$ divergences. The time $t \in [0,8]$ is discretized to have 1001 equally spaced knots, including endpoints.

\Cref{fig:non-gaussian-warmup} plots the convergence in relative entropy and $\chi^2$ for these three preconditionings. While the entropy decay rate is slightly slower at small time for the covariance preconditioning, the dynamics warm up quickly, satisfying $C_t\succeq0.9\Sigma_\pi$ at approximately $t\approx3.98$. After this time, the rates of the covariance and fixed preconditioning are visually identical.

We now work with the mean-field and finite-ensemble dynamics \cref{eq:intro-sde,eq:finite-ensemble}, and consider the target $\pi = \pi'$ and initialization $\rho_0 = \rho_0'$ without scaling. We compare the corrected finite-ensemble dynamics \cref{eq:finite-ensemble} with particles \(Z_t^{i,J}\), and its mean-field counterpart \(\bar Z_t^i\) with covariance as computed by numerical integration. The time step is taken to be $0.0025$ with coupled Brownian increments. The particle initializations $Z_0^{i,J} = \bar Z_0^i$ are i.i.d.\ according to $\rho_0$, and experiments are averaged over 200 runs. 

For the synchronous coupling, we consider the pointwise and pathwise coupling errors $D_J$ and $P_J$ respectively, defined as
\[
 D_J(t)\coloneqq \left[\frac1J\sum_{i=1}^J
 \E|Z_t^{i,J}-\bar Z_t^i|_{\Sigma_{\pi}^{-1}}^2\right]^{1/2}, \ 
P_J(T)\coloneqq
\left[
\frac1J\sum_{i=1}^J
\mathbb E\sup_{t \in [0,T]}
|Z_t^{i,J}-\bar Z_t^i|_{\Sigma_\pi^{-1}}^2
\right]^{1/2}.
\]

\begin{figure}[t]
\centering
\includegraphics[width=0.96\textwidth]{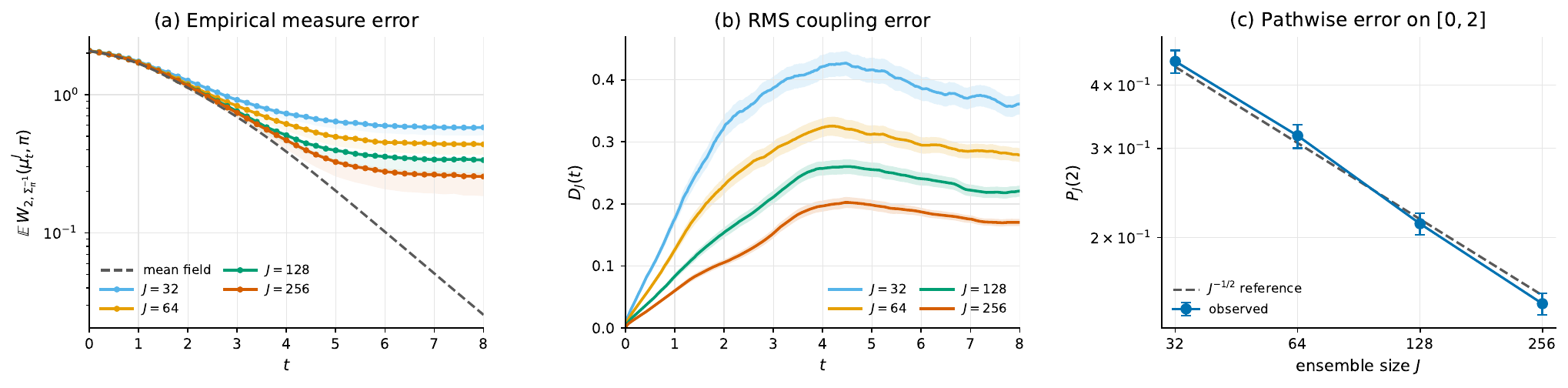}
\caption{Comparison of the corrected finite-ensemble dynamics and the mean field dynamics. (a) Expected $\Sigma_\pi^{-1}$-weighted Wasserstein distance of the empirical measures and mean field dynamics to the target. (b) Pointwise coupling error \(D_J(t)\) against time, which decays as $J$ increases at approximately the predicted $J^{-1/2}$ rate. (c) Pathwise coupling error \(P_J(2)\) over $[0,2]$.
Bands and error bars indicate a 95\% confidence over 200 independent runs. }
\label{fig:non-gaussian-poc}
\end{figure}

\Cref{fig:non-gaussian-poc} compares the corrected finite-ensemble dynamics with the mean field dynamics for particle counts $J \in \{32,64,128,256\}$. Let $\mu_t^J$ denote the empirical distribution under \cref{eq:finite-ensemble}. Subfigure (a) plots the expected Wasserstein distance of the empirical measures to the target $\mathbb{E} W_{2, \Sigma_\pi^{-1}}(\mu_t^J, \pi)$, where the Wasserstein distance is approximated using Sinkhorn iterations, transporting the empirical measure to a $96\times 96$ quantization of $\pi$. We observe that the empirical distributions converge, up to an error incurred by the empirical approximation.

\Cref{fig:non-gaussian-poc}(b,c) plots the pointwise errors $D_J(t)$ and the pathwise error $P_J(2)$. We see that both errors are bounded and decay roughly as $J^{-1/2}$. The slope in (c) is approximately $-0.54$, which is consistent with the predicted $J^{-1/2}$ scaling in Proposition \ref{prop:finitePropChaos}. 

The coupling error $D_J$ also controls the Wasserstein distance between marginals under the ensemble dynamics \cref{eq:finite-ensemble} and the target. By exchangeability and the triangle inequality,
\begin{equation*}
\begin{split}
 W_{2,\Sigma_{\pi}^{-1}}\!
 \left(\law(Z_t^{1,J}),\pi\right)
 &\le D_J(t)
 +W_{2,\Sigma_{\pi}^{-1}}\left(\law(\bar Z_t^{1}),\pi\right) \eqqcolon U_J(t).
\end{split}
\end{equation*}

\begin{figure}[t]
    \centering
    \includegraphics[width=0.95\linewidth]{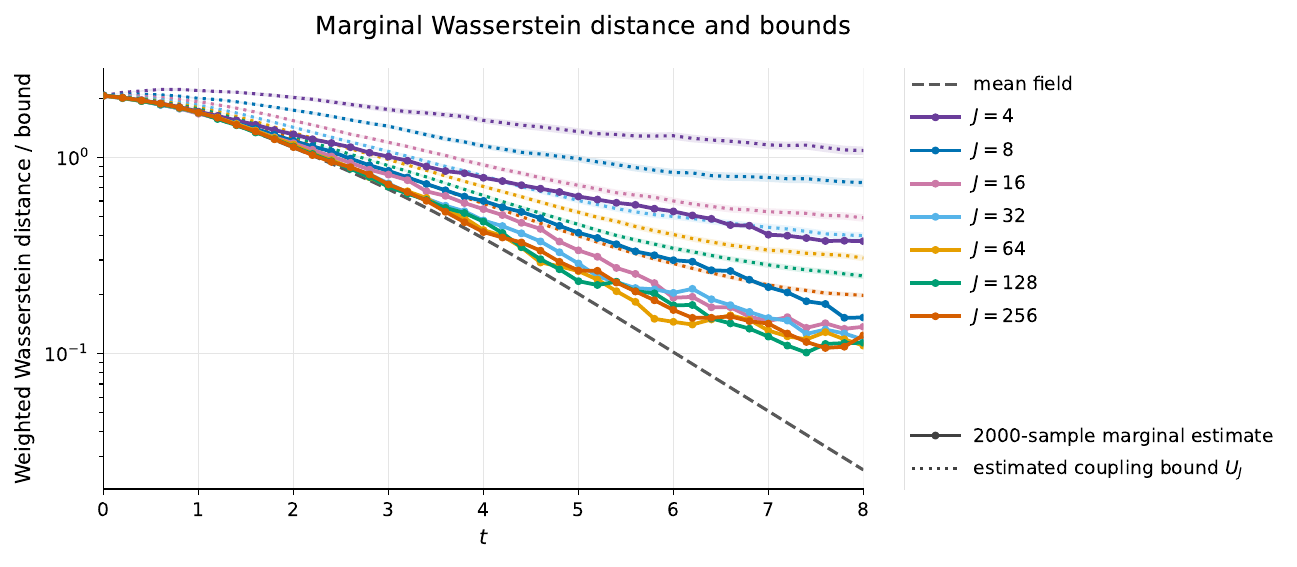}
    \caption{Wasserstein distance between the target and the marginal distribution of a single particle, as estimated using 2000 independent runs. The upper bounds are estimated using the numerical integration for the mean field dynamics, plus the coupling error estimated previously. The estimates at longer times are noisier due to the finite number of runs.}
    \label{fig:bimodalBounds}
\end{figure}

\Cref{fig:bimodalBounds} plots the estimated marginal Wasserstein distance of a single particle for $J \in \{4,8,..,256\}$, estimated using 2000 independent runs. These are compared with estimates of the upper bounds $U_J(t)$, computed using Monte Carlo estimates and numerical integration for the respective terms. We observe that the bound is quite loose, as the finite-ensemble dynamics become more faithful as the number of particles increases. Furthermore, the distances all decrease up to the empirical fluctuation.

\section*{Acknowledgments}
 We are grateful to OpenAI's GPT-5.6 and GPT-6.2 for many helpful conversations,
especially about the entropy-to-covariance estimate in
Lemma~\ref{lem:entropy-cov-floor}, the numerical experiments, and for polishing the writing and checking typos. The authors retain full responsibility for the mathematical correctness of this manuscript. 
YC also thanks Jiaoyang Huang for discussions of
Lemma~\ref{lem:entropy-cov-floor}.

\bibliographystyle{siamplain}
\bibliography{references}
\end{document}